\documentclass[11pt]{article}
\usepackage[T1]{fontenc}
\usepackage{lmodern,amsmath,amssymb,amsthm,mathtools,mathrsfs}
\usepackage{microtype,enumitem,booktabs,longtable,tabularx,array,float,needspace}
\usepackage[a4paper,margin=27mm]{geometry}
\usepackage[hidelinks,hypertexnames=false,bookmarksdepth=2]{hyperref}
\numberwithin{equation}{section}
\newtheorem{theorem}{Theorem}[section]
\newtheorem{lemma}[theorem]{Lemma}
\newtheorem{proposition}[theorem]{Proposition}
\newtheorem{corollary}[theorem]{Corollary}
\theoremstyle{definition}

\newtheorem{remark}[theorem]{Remark}

\newcommand{\T}{\mathbb T}
\newcommand{\R}{\mathbb R}
\newcommand{\Z}{\mathbb Z}
\newcommand{\Cent}{\operatorname{Cent}^{\omega}}
\newcommand{\rot}{\operatorname{rot}}
\newcommand{\Diff}{\operatorname{Diff}^{\omega}_+(\T)}

\newcommand{\C}{\mathbb C}
\newcommand{\runinhead}[1]{\par\addvspace{\baselineskip}\noindent\textbf{#1}}
\hypersetup{
  pdftitle={A Centralizer Dichotomy for the Arnold Family},
  pdfauthor={Wen Si}
}
\title{A Centralizer Dichotomy for the Arnold Family}
\author{{\sc Wen Si}\thanks{E-mail: \texttt{siwenmath@sdu.edu.cn}}\\
  {\small School of Mathematics, Shandong University}\\
  {\small Jinan, Shandong 250100, People's Republic of China}
}
\date{}

\begin{document}
\raggedbottom
\maketitle
\begin{abstract}
We classify the global orientation-preserving real analytic centralizer of every Arnold circle diffeomorphism $x\mapsto x+a+b\sin(2\pi x)$ with $0<b<(2\pi)^{-1}$. For an irrational analytically linearizable map, the centralizer is the analytic conjugate of the full rotation group. In every other case it consists exactly of the integer iterates. The parabolic rational case is due to Avila--Cheraghi--Eliad. For hyperbolic rational parameters, synchronized basin linearizers and an exact critical-value spectrum force integral return times. For nonlinearizable irrational parameters, Inou's normalized commuting graph gives two global semiconjugating projections on the punctured plane. We prove that its source dynamics has no nonzero finite asymptotic values and has uniformly finite critical fibers. Ng's common-right-factor theorem, together with an equivariant form of the Eremenko--Rubel factorization theorem, then removes one iterate from every critical projection while leaving the source dynamics fixed. A single source critical point bounds the number of these removals by its finite postcritical depth. The resulting finite-prefix rigidity excludes every additional commutant, including finite torsion, iterative roots, and rationally independent irrational commutants. The classification does not require an explicit arithmetic formula for the Herman-ring threshold.
\end{abstract}

\runinhead{2020 Mathematics Subject Classification.}
37E10, 37F10, 30D05.

\vskip 2mm
\setcounter{tocdepth}{1}
\tableofcontents
\setcounter{tocdepth}{2}

\section{Introduction and main results}
The centralizer of a dynamical system records the changes of coordinates
which preserve its dynamics. For an irrational rotation of the circle,
every orientation-preserving commuting homeomorphism is another rotation.
An analytic conjugacy therefore gives a full circle of analytic symmetries.
Failure of analytic linearization does not, by itself, force these symmetries
to be integer iterates. P\'erez-Marco constructed nonlinearizable analytic
circle diffeomorphisms with uncountable centralizers, including infinitely
many finite-order symmetries \cite{PerezMarco1995}. A rigidity theorem
for an explicit family must consequently use more than irrationality and
nonlinearizability.

The Arnold family is a natural setting for this question because its real
dynamics exhibits both rational tongues and irrational rotation regimes,
while its holomorphic complexification has only two critical points.
Avila--Cheraghi--Eliad \cite{ACE} proved rigidity at parameters with a
parabolic cycle and constructed irrational parameters with trivial
centralizer on every fixed-$b$ slice. The rotation numbers of their
examples are dense. We prove a pointwise dichotomy for the whole family
in the open diffeomorphism range with nonzero forcing. The new cases are
all hyperbolic rational parameters and all nonlinearizable irrational
parameters. The parabolic case retains its original attribution.

For $a\in\mathbb R$ and $0<b<(2\pi)^{-1}$, set
\begin{equation}\label{eq:Arnold-lift}
 F(z)=F_{a,b}(z)=z+a+b\sin(2\pi z),\qquad F(z+1)=F(z)+1.
\end{equation}
Its real restriction induces $f=f_{a,b}\in\Diff$, since
\[
 F'(x)=1+2\pi b\cos(2\pi x)>0.
\]
The parameter $a$ is taken modulo $1$ for the circle map, but a real representative is fixed whenever we use the entire lift. We distinguish $F$, its return lifts, and the circle map $f$. The centralizer studied here is
\[
 \Cent(f)=\{g\in\Diff:gf=fg\}.
\]
It is called trivial if it consists exactly of $\langle f\rangle=\{f^k:k\in\mathbb Z\}$. Local germs at a periodic point are not automatically elements of this global circle group.

\begin{theorem}[Complete centralizer dichotomy]\label{thm:complete-centralizer}
Let $f=f_{a,b}$ with $a\in\mathbb R$ and $0<b<(2\pi)^{-1}$.
If $f$ has irrational rotation number and is analytically linearizable,
choose $\varphi\in\Diff$ with $\varphi f\varphi^{-1}=R_\alpha$.
Then
\[
 \Cent(f)=\{\varphi^{-1}R_t\varphi:t\in\mathbb T\}.
\]
For every other parameter,
\[
 \Cent(f)=\langle f\rangle=\{f^n:n\in\mathbb Z\}.
\]
\end{theorem}
\begin{proof}
The linearizable case is Corollary~\ref{cor:centralizer-forms}.
The rational case is Theorem~\ref{thm:rational-rigidity}.
The nonlinearizable irrational case is
Theorem~\ref{thm:irrational-nonlinearizable-rigidity} below.
\end{proof}

\begin{theorem}[Rational-parameter rigidity]\label{thm:rational-rigidity}
For every $a\in\mathbb R$ and $0<b<(2\pi)^{-1}$,
\begin{equation}\label{eq:rational-main}
 \rot(f_{a,b})\in\mathbb Q/\mathbb Z
 \quad\Longrightarrow\quad
 \Cent(f_{a,b})=\langle f_{a,b}\rangle.
\end{equation}
Every centralizer element has a unique integer exponent.
\end{theorem}

Avila--Cheraghi--Eliad \cite[Theorem 4.3]{ACE} proved \eqref{eq:rational-main} whenever there is a parabolic periodic cycle. They also constructed irrational parameters with trivial centralizer whose rotation numbers are dense on every fixed-$b$ slice. We use their parabolic theorem without claiming a new proof of it. Our contribution to Theorem~\ref{thm:rational-rigidity} is the following hyperbolic theorem.

\begin{theorem}[Hyperbolic return rigidity]\label{thm:hyperbolic-rigidity}
Suppose the translation number of the chosen lift $F$ is $p/q$, where $q\geq1$ and $p,q$ are relatively prime, and every periodic point of $f$ is hyperbolic. Put
\begin{equation}\label{eq:return-lift}
 Q(z)=F^q(z)-p.
\end{equation}
Then $\Cent(f)=\langle f\rangle$. Moreover, let $r$ be any attracting fixed point of $Q$, and let $u$ be an adjacent repelling fixed point. On the closed interval with endpoints $u,r$, every increasing analytic commutant of $Q$, analytic with nonzero derivative at the endpoints, is $Q^k$ for a unique $k\in\mathbb Z$.
\end{theorem}

The return $Q$ is an entire function, not an inverse branch. It satisfies
\begin{equation}\label{eq:return-commutation}
 QF=FQ,\qquad Q(z+1)=Q(z)+1,\qquad Q^n(z)=F^{qn}(z)-np.
\end{equation}
These identities depend on the integrality of $p$. They prevent an ambiguity between a periodic orbit on the circle and the fixed points of a return lift.

\paragraph{Hyperbolic rigidity through a critical-value spectrum.}
The hyperbolic proof uses two conjugate nonzero Koenigs values, whose moduli agree. For $Q=F^q-p$, the chain rule creates many critical points. We prove that those in one full attracting basin reach the same original critical pair at the same phase $\ell\in\{0,\ldots,q-1\}$. The phase relation identifies all their attracting Koenigs values with one conjugate pair. A separate inverse-branch argument excludes zero values. Both statements are proved before any use of critical-value rigidity.

The entire Poincar\'e function $L$ at the repelling endpoint and the basin Koenigs function $\chi$ give a composition $\mathcal K=\chi\circ L$ on a specified component $\mathcal D$. We establish
\[
 \operatorname{CV}(\mathcal K)
 =\{A\mu^j:j\in\mathbb Z\}\cup\{\overline A\mu^j:j\in\mathbb Z\},
 \qquad A\neq0,\quad 0<\mu<1.
\]
The two orbits may coincide. Their equal modulus is sufficient in either case. The published ingredient used to lift paths is the singular-value identity for Poincar\'e functions in \cite[Proposition 3.2(ii)]{MBP}. The critical capture, phase synchronization, nonvanishing, component accessibility, and maximal-domain argument are given below.

\paragraph{The nonlinearizable irrational mechanism.}
There are no attracting basins or repelling real endpoints in this case.
We instead use Inou's graph normalization \cite{InouLocal}, whose source
surface is forced to be the punctured plane by the invariant analytic
circle. Its canonical projections have critical values on exact initial
segments of the actual postcritical orbit. Global uniqueness of an
image-curve germ on this normalization gives a uniform bound on the
number of critical points in any one fiber of the source dynamics.
An accessible-end argument separately excludes asymptotic values of
that dynamics. Neither statement asserts that a projection is proper.

For a critical projection, Ng's theorem \cite{Ng2001} gives a
transcendental generalized common right factor with the source dynamics.
We prove that the greatest factor of Eremenko--Rubel
\cite{EremenkoRubel1996} can be chosen within the class of real entire
circle lifts. Finite critical fibers and absence of asymptotic values
make the remaining left factor affine. Thus one iterate can be removed
from the projection without changing its source dynamics. A fixed
critical point then gives a strictly decreasing nonnegative depth,
which rules out an infinite removal process. All projections have
finite critical prefixes, and the finite-prefix theorem excludes an
extra commutant. This argument treats finite order and both arithmetic
types of extra irrational commutants at once.

\paragraph{Relation to linearization and composition theory.}
Geyer \cite{Geyer} proves Brjuno necessity for analytic linearization
in the Arnold family and determines the relevant complex dynamics.
Fagella--Geyer \cite{FG} describe the interval of Herman-ring parameters
on a fixed irrational slice. These results locate the linearizable
regime, but do not classify its complementary centralizers.
Our theorem specifies the centralizer on that entire complement.
It does not give an explicit arithmetic formula for the endpoint
$b_*(\theta)$ of the Herman-ring interval.

The globalization framework of Inou \cite{InouLocal} and the
composition theorems of Ng \cite{Ng2001} and Eremenko--Rubel
\cite{EremenkoRubel1996} are essential inputs. The additional
ingredients here concern the particular normalized Arnold
correspondence: its critical fibers, its ends, and the termination
of factor removal with the source dynamics fixed. Globalization
produces a correspondence and does not by itself produce a global
holomorphic extension of the circle commutant. This distinction
also separates the present problem from the local quadratic-germ
problem considered in \cite{SiQuadratic}.

For an irrational Arnold map, an extra analytic commutant forces
simultaneous analytic linearization by
Corollary~\ref{cor:irrational-rigidity-consequences}. This is a
family-specific conclusion. It does not settle the general optimal
arithmetic condition for simultaneous linearization discussed in
\cite[p.~887]{ACE}.

\paragraph{Organization.}
Section~\ref{sec:rational-centralizers} proves the classification at
rational rotation numbers. Section~\ref{sec:global-correspondences}
handles the linearizable irrational case and constructs the normalized
graph for the nonlinearizable case. Section~\ref{sec:ramification}
studies the ramification of the projections and the singular values
of the source dynamics.
Section~\ref{sec:factorization} uses these properties to prove
nonlinearizable irrational rigidity.

\section{Centralizers at rational rotation numbers}
\label{sec:rational-centralizers}
We first establish the inverse-branch and basin properties of the entire
Arnold lift. These give an exact critical-value set for the bridge between
the attracting and repelling coordinates. Its dilation symmetries determine
the interval commutants, from which we obtain the rational classification.

\subsection{Entire lifts, inverse branches, and attracting basins}
For an entire map $H$, write $\operatorname{Crit}(H)=\{H'=0\}$ and
\[
 \operatorname{CV}(H)=H(\operatorname{Crit}(H)).
\]
Let $S(H)$ be the closure of its finite critical and finite asymptotic values, and let
\[
 \mathscr P(H)=\overline{\bigcup_{n\geq0}H^n(S(H))}^{\,\mathbb C}.
\]
We use the usual inverse-function meaning of these singular sets. Outside $S(H)$, inverse elements admit path continuation, and the restriction over its complement is a covering. This is also the convention in \cite[Sections 2--3]{MBP}.

\begin{lemma}[No finite asymptotic values of the lift]\label{lem:no-asymptotic}
The entire function $F$ in \eqref{eq:Arnold-lift} has no finite asymptotic value. Its critical points are exactly
\begin{equation}\label{eq:original-critical-pair}
 c_\pm+k,\qquad c_\pm=\frac12\pm i\delta,\qquad
 \delta=\frac{1}{2\pi}\operatorname{arcosh}\frac1{2\pi b},\qquad k\in\mathbb Z.
\end{equation}
They are simple and nonreal. Their critical values are
\[
 F(c_\pm+k)=\frac12+a+k\pm i\eta,\qquad
 \eta=\frac{\operatorname{arcosh}(1/(2\pi b))-\sqrt{1-4\pi^2b^2}}{2\pi}>0.
\]
\end{lemma}
\begin{proof}
The derivative equation is $\cos(2\pi z)=-(2\pi b)^{-1}$. It gives \eqref{eq:original-critical-pair}, with
\[
 F''(c_\pm)=\pm 2\pi i\sqrt{1-4\pi^2b^2}\neq0.
\]
Substitution gives the critical values. Writing $v=\operatorname{arcosh}(1/(2\pi b))>0$, the inequality $v>\tanh v$ proves $\eta>0$.

Suppose a continuous curve $z(t)=x(t)+iy(t)$ tends to infinity while $F(z(t))$ tends to a finite value. If $|y(t)|$ has a bounded subsequence, then
\[
 |F(z)-z|\leq |a|+b\cosh(2\pi y)
\]
contradicts $|z(t)|\to\infty$ on that subsequence. Thus $|y(t)|\to\infty$. On a tail its sign is constant. By conjugation we may suppose $y(t)\to+\infty$. Since
\[
 \sin(2\pi z)=\frac i2e^{-2\pi iz}(1-e^{4\pi iz}),
\]
we obtain
\[
 \frac{e^{-2\pi iz}}{z}\longrightarrow\frac{2i}{b},\qquad
 |z|e^{-2\pi y}\longrightarrow\frac b2.
\]
Consequently $y/|z|\to0$, $|x|/|z|\to1$, and $x$ tends to one of the two real infinities with a fixed sign $\sigma\in\{1,-1\}$. The phases then give
\[
 e^{-2\pi i x(t)}\longrightarrow i\sigma.
\]
A continuous real function tending to either infinity crosses infinitely many integers and half-integers. The phases along those crossings are $1$ and $-1$, a contradiction.
\end{proof}

\begin{lemma}[Stability under composition]\label{lem:no-asymptotic-composition}
If two nonconstant entire functions $H_1,H_2$ have no finite asymptotic values, then $H_1\circ H_2$ has none. In particular, every iterate of $F$, every return $Q=F^q-p$, and every iterate of $Q$ have no finite asymptotic values.
\end{lemma}
\begin{proof}
Suppose $z(t)\to\infty$ and $H_1(H_2(z(t)))\to w\in\mathbb C$. Put $v(t)=H_2(z(t))$. If $|v(t)|\to\infty$, then $w$ is an asymptotic value of $H_1$. Otherwise $v(t)$ has a finite cluster point $v_*$ and $H_1(v_*)=w$.

Choose a small closed disc $D_*$ about $v_*$ whose only solution of $H_1(v)=w$ is $v_*$, with no such solution on its boundary. Set
\[
 \epsilon=\min_{v\in\partial D_*}|H_1(v)-w|>0.
\]
On a sufficiently late tail, $|H_1(v(t))-w|<\epsilon/2$. Once that tail enters $D_*$, it cannot leave, by continuity and the boundary inequality. All its cluster points inside $D_*$ must equal $v_*$. Thus $v(t)\to v_*$, making $v_*$ a finite asymptotic value of $H_2$. Both alternatives are impossible. Iteration and translation of the target prove the last assertions.
\end{proof}

For an attracting fixed point $r$ of an entire function $H$, write
\[
 \mathcal A_r(H)=\{z:H^n(z)\to r\},
\]
and let $U_r(H)$ be the connected component containing $r$. Convergence is uniform on compact subsets of this basin. Indeed, a small trapping neighborhood of $r$ contracts, and a compact set is covered by finitely many neighborhoods which enter that trapping neighborhood after finitely many iterates.

\begin{lemma}[Critical capture by a proper immediate basin]\label{lem:immediate-capture}
Suppose $H$ has no finite asymptotic values, $H(r)=r$, and $0<|H'(r)|<1$. If $U=U_r(H)\neq\mathbb C$, then $U$ is simply connected and contains a critical point of $H$.
\end{lemma}
\begin{proof}
For a Jordan curve $\gamma\subset U$, compact convergence gives
\[
 \max_{z\in\gamma}|H^n(z)-r|\longrightarrow0.
\]
Since $H^n-r$ is entire, the maximum principle gives the same convergence throughout the bounded region enclosed by $\gamma$. That region belongs to $\mathcal A_r(H)$ and is connected to $\gamma$ in the basin, so it belongs to $U$. The Jordan-curve characterization of simply connected planar domains proves that $U$ is simply connected.

Assume now that $H'$ has no zero in $U$. We show that the local inverse fixing $r$ continues along every path in $U$. A continued inverse path remains in $U$, because $U$ is the component of $H^{-1}(U)$ containing $r$. If the lift fails at a finite parameter time and has a finite cluster point $z_*$, then $H(z_*)\in U$. Hence $z_*$ belongs to the basin. As a cluster point of $U$ inside that open basin, it belongs to $U$ itself. Since $H'(z_*)\neq0$, the local inverse at $z_*$ continues the path, a contradiction. If the lift has no finite cluster point, it tends to infinity and its image tends to the finite endpoint of the target path. This would be a finite asymptotic value of $H$.

By the monodromy theorem and simple connectedness of $U$, the inverse element therefore gives a holomorphic map $h:U\to U$. It satisfies $Hh=\operatorname{id}$, and $hH=\operatorname{id}$ first near $r$ and then throughout $U$. Thus $H|_U$ is an automorphism. A Riemann map of the proper simply connected domain $U$ to the unit disc takes $r$ to $0$. An automorphism of the disc fixing $0$ has derivative of modulus $1$. This contradicts $|H'(r)|<1$.
\end{proof}

\begin{lemma}[An isolated postsingular set cannot support a nonzero attracting multiplier]
\label{lem:postsingular-accumulation}
Suppose that $H$ and all its iterates have no finite asymptotic values, $r$ is an attracting fixed point with $0<|H'(r)|<1$, and $U_r(H)\neq\mathbb C$. Then every neighborhood of $r$ contains a point of $\mathscr P(H)$ different from $r$.
\end{lemma}
\begin{proof}
Suppose a disc $B=D(r,\epsilon)\Subset U_r(H)$ satisfies
\begin{equation*}
 B\cap\mathscr P(H)\subset\{r\}.
\end{equation*}
For every $n\geq1$, the chain rule gives
\[
 \operatorname{CV}(H^n)\subset
 \bigcup_{j=0}^{n-1}H^j(\operatorname{CV}(H))\subset\mathscr P(H).
\]
The absence of finite asymptotic values of $H^n$ then implies $S(H^n)\subset\mathscr P(H)$. Thus inverse elements of $H^n$ continue along every path in $B\setminus\{r\}$.

Let $h_n$ initially be the local inverse of $H^n$ fixing $r$, which exists because $H'(r)\neq0$. Choose a basepoint sufficiently close to $r$ that this inverse is holomorphic on a disc containing the basepoint and $r$. Its monodromy around a small circle enclosing $r$ is trivial. Such a circle generates the fundamental group of $B\setminus\{r\}$. Continuation therefore yields a single-valued inverse on that punctured disc. It agrees with the original inverse near $r$, so it extends across $r$ and gives
\[
 h_n:B\to\mathbb C,\qquad H^n h_n=\operatorname{id},\qquad
 h_n(r)=r,\qquad h_n'(r)=H'(r)^{-n}.
\]
Every point of $h_n(B)$ belongs to $\mathcal A_r(H)$, since its $n$th iterate lies in $B\Subset U_r(H)$. Connectedness and $h_n(r)=r$ give $h_n(B)\subset U_r(H)$.

By Lemma~\ref{lem:immediate-capture}, $U_r(H)$ is simply connected. Let $\psi:U_r(H)\to\mathbb D$ be a Riemann map with $\psi(r)=0$. Applying Schwarz's lemma to $\psi\circ h_n$ on $B$ gives
\[
 |\psi'(r)|\,|H'(r)|^{-n}\leq\epsilon^{-1}\qquad(n\geq1),
\]
which contradicts $0<|H'(r)|<1$. This proves the assertion.
\end{proof}

\subsection{Phase synchronization of the return}
\label{sec:phase-synchronization}
Assume the hypotheses of Theorem~\ref{thm:hyperbolic-rigidity}, and use \eqref{eq:return-lift}. The real function $Q(x)-x$ is $1$-periodic and is not identically zero. Indeed $F^q$ has critical points, whereas $z\mapsto z+p$ does not. Its real zeros in one period are finite. They exist by the rational rotation number and are simple by hyperbolicity. The signs of $Q(x)-x$ therefore alternate, so there are both attracting and repelling fixed points.

Choose an attracting fixed point $r$ and put
\[
 \mu=Q'(r)\in(0,1),\qquad r_j=F^j(r)\quad(0\leq j\leq q).
\]
The points $r_0,\ldots,r_{q-1}$ are distinct modulo $\mathbb Z$, and $r_q=r+p$. By \eqref{eq:return-commutation}, all $r_j$ are fixed points of $Q$. Differentiating that commutation identity gives $Q'(r_j)=\mu$.

\begin{lemma}[A single phase captures the original critical pair]\label{lem:phase-capture}
There exist $\ell\in\{0,\ldots,q-1\}$, $k_0\in\mathbb Z$, and $d\in U_r(Q)\cap\operatorname{Crit}(Q)$ such that
\begin{equation}\label{eq:captured-original-critical}
 F^\ell(d)=c_++k_0,
 \qquad Q^n(c_\pm+k)\longrightarrow r_\ell+k-k_0
 \quad(k\in\mathbb Z).
\end{equation}
For every $e\in\mathcal A_r(Q)\cap\operatorname{Crit}(Q)$, an occurrence of an original critical point among its first $q$ iterates must have the same phase and translate:
\begin{equation}\label{eq:phase-lock}
 F^j(e)=c_\pm+k,\quad 0\leq j<q
 \quad\Longrightarrow\quad j=\ell,\quad k=k_0.
\end{equation}
In particular, $\overline d\in U_r(Q)\cap\operatorname{Crit}(Q)$ and $F^\ell(\overline d)=c_-+k_0$.
\end{lemma}
\begin{proof}
The immediate basin $U_r(Q)$ is proper, since a real repelling fixed point does not belong to it. Lemmas~\ref{lem:no-asymptotic-composition} and~\ref{lem:immediate-capture} give a point $d\in U_r(Q)$ with $Q'(d)=0$. The chain rule gives
\[
 (F^q)'(d)=\prod_{j=0}^{q-1}F'(F^j(d))=0.
\]
Hence $F^\ell(d)=c_\sigma+k_0$ for some phase $\ell$, sign $\sigma$, and integer $k_0$. Since $Q$ is real and $r$ is real, its immediate basin is invariant under conjugation. Replacing $d$ by $\overline d$ if necessary gives the plus sign. The commutation with $F$ now yields
\[
 Q^n(c_++k_0)=F^\ell(Q^n(d))\longrightarrow F^\ell(r)=r_\ell.
\]
Conjugation and integer translation give all limits in \eqref{eq:captured-original-critical}.

For an arbitrary $e\in\mathcal A_r(Q)$ as in \eqref{eq:phase-lock}, the same computation gives
\[
 Q^n(c_\pm+k)=F^j(Q^n(e))\longrightarrow r_j.
\]
Comparison with \eqref{eq:captured-original-critical} gives $r_j=r_\ell+k-k_0$. Distinctness of the $q$ cycle points modulo $\mathbb Z$ forces $j=\ell$, and then $k=k_0$.
\end{proof}

\begin{lemma}[Uniqueness of the attracting cycle]\label{lem:unique-cycle}
The circle map $f$ has exactly one attracting cycle. It has $q$ attracting and $q$ repelling periodic points, alternating in cyclic order.
\end{lemma}
\begin{proof}
Let $s$ be any other attracting fixed point of the return lift $Q$. Its immediate basin is again proper, so it contains a critical point $e$ of $Q$. For some $0\leq j<q$,
\[
 F^j(e)=c_\pm+k.
\]
Taking $Q$-iterates and using \eqref{eq:captured-original-critical}, we obtain
\[
 F^j(s)=r_\ell+k-k_0=F^\ell(r)+k-k_0.
\]
The real restriction of $F^j$ is an increasing diffeomorphism of $\mathbb R$. Its inverse, used only on the real line, shows that $s$ projects to the same circle cycle as $r$. Thus there is exactly one attracting cycle, of period $q$. Alternation of the simple zeros of $Q(x)-x$ gives exactly $q$ repelling points as well. This is consistent with Geyer's critical-orbit description \cite[Lemma 4.7]{Geyer}, but the lift-level conclusion needed here follows directly from critical capture.
\end{proof}

\begin{lemma}[A countable postsingular set]\label{lem:countable-postsingular}
The set $S(Q)$ is a closed discrete set of actual critical values. The postsingular set $\mathscr P(Q)$ is countable. All its finite accumulation points belong to
\begin{equation*}
 \mathcal R=\{r_j+k:0\leq j<q,\ k\in\mathbb Z\}\subset\mathbb R.
\end{equation*}
If either original critical point is eventually mapped by $Q$ onto its limiting fixed point, then $\mathscr P(Q)$ is discrete.
\end{lemma}
\begin{proof}
If $Q'(e)=0$, choose $j\in\{0,\ldots,q-1\}$ with $F^j(e)=c_\pm+k$. Then
\[
 Q(e)=F^{q-j}(c_\pm)+k-p.
\]
Consequently
\begin{equation}\label{eq:finite-critical-generators}
 \operatorname{CV}(Q)\subset
 \bigcup_{t=1}^{q}\{F^t(c_+)+k,\ F^t(c_-)+k:k\in\mathbb Z\}.
\end{equation}
The right-hand side is locally finite. Its subsets are closed, so $\operatorname{CV}(Q)$ is closed and discrete. There are no finite asymptotic values by Lemma~\ref{lem:no-asymptotic-composition}, hence $S(Q)=\operatorname{CV}(Q)$.

For $1\leq t\leq q$, \eqref{eq:captured-original-critical} and the commutation identities give
\begin{equation}\label{eq:postsingular-sequences}
 Q^n(F^t(c_\pm))=F^t(Q^n(c_\pm))
 \longrightarrow F^t(r_\ell-k_0).
\end{equation}
Each sequence is bounded and its limit belongs to the real cycle lattice $\mathcal R$. Together with integer translates, finitely many such sequences contain every forward orbit starting in \eqref{eq:finite-critical-generators}. On a compact set only finitely many translates can occur. Taking their closure adds only points in $\mathcal R$. This proves countability and the assertion about accumulation points.

If $Q^N(c_++k_0)=r_\ell$ for some $N$, conjugation gives the same for the lower critical point. Every sequence in \eqref{eq:postsingular-sequences} is then eventually constant. Its union with integer translates is discrete, so $\mathscr P(Q)$ is discrete as well.
\end{proof}

\subsection{Basin Koenigs functions and nonzero marked values}
For each $j$, let $\chi_j$ be the normalized Koenigs function on the full basin $\mathcal A_{r_j}(Q)$. It is defined first on a small trapping neighborhood by
\[
 \chi_j(r_j)=0,\quad \chi_j'(r_j)=1,\quad
 \chi_j(Q(w))=\mu\chi_j(w),
\]
and then on all components of the full basin by
\begin{equation}\label{eq:global-koenigs}
 \chi_j(w)=\mu^{-N}\chi_{j,\mathrm{loc}}(Q^N(w))
\end{equation}
for sufficiently large $N$. The local functional equation makes this independent of $N$. It is a single-valued holomorphic function, and
\begin{equation}\label{eq:koenigs-zero-set}
 \chi_j(w)=0\quad\Longleftrightarrow\quad Q^N(w)=r_j
 \text{ for some }N\geq0.
\end{equation}
Reality and normalization give $\chi_j(\overline w)=\overline{\chi_j(w)}$. We write $\chi=\chi_0$.

Let $D_j=(F^j)'(r)>0$, with $D_0=1$. Local uniqueness of the normalized linearizer gives an intertwining identity, and \eqref{eq:global-koenigs} extends it to the full basin:
\begin{equation}\label{eq:phase-koenigs}
 \chi_j(F^j(w))=D_j\chi(w)\qquad(w\in\mathcal A_r(Q)).
\end{equation}
To verify this extension without a connectedness assumption on the full basin, apply the local identity to $Q^N(w)$ and use $F^jQ^N=Q^NF^j$ and \eqref{eq:global-koenigs} on both sides.

\begin{proposition}[Only two nonzero Koenigs critical values]\label{prop:two-marked-values}
With $d,\ell,k_0$ from Lemma~\ref{lem:phase-capture}, set
\begin{equation*}
 A=D_\ell^{-1}\chi_\ell(c_++k_0).
\end{equation*}
Then $A\neq0$ and
\begin{equation*}
 \{\chi(e):e\in\mathcal A_r(Q)\cap\operatorname{Crit}(Q)\}
 =\{A,\overline A\}.
\end{equation*}
The values in this set may coincide. They are attained at $d,\overline d\in U_r(Q)$, respectively, and
\begin{equation}\label{eq:crit-not-postsingular}
 \mathcal A_r(Q)\cap\operatorname{Crit}(Q)\cap\mathscr P(Q)=\varnothing.
\end{equation}
\end{proposition}
\begin{proof}
For a critical point $e\in\mathcal A_r(Q)$, Lemma~\ref{lem:phase-capture} gives $F^\ell(e)=c_\pm+k_0$. Equation~\eqref{eq:phase-koenigs} therefore gives $\chi(e)=A$ or $\overline A$. Both values are attained at $d$ and $\overline d$.

Suppose $A=0$. By \eqref{eq:koenigs-zero-set}, the point $c_++k_0$ is eventually mapped by $Q$ to $r_\ell$. Lemma~\ref{lem:countable-postsingular} makes $\mathscr P(Q)$ discrete. This contradicts Lemma~\ref{lem:postsingular-accumulation} at $r$, since its multiplier is $0<\mu<1$. Thus $A\neq0$.

Every real point has $Q'(x)>0$, so a critical point $e\in\mathcal A_r(Q)$ is nonreal. By Lemma~\ref{lem:countable-postsingular}, no nonreal point is an accumulation point of $\mathscr P(Q)$. If $e\in\mathscr P(Q)$, it must consequently be an actual postcritical point,
\[
 e=Q^N(e_0),\qquad e_0\in\operatorname{Crit}(Q),\qquad N\geq1.
\]
Complete invariance of $\mathcal A_r(Q)$ implies $e_0\in\mathcal A_r(Q)$. Both Koenigs values have modulus $|A|$, but
\[
 |A|=|\chi(e)|=\mu^N|\chi(e_0)|=\mu^N|A|,
\]
which is impossible. This proves \eqref{eq:crit-not-postsingular}.
\end{proof}

\begin{remark}[Why equal modulus replaces odd symmetry]
For $a=0,q=1$, an odd local symmetry at the attracting point makes $A$ purely imaginary. Neither the present proposition nor the rigidity argument below needs that stronger property. Complex conjugation, the positivity of $D_\ell$, and nonvanishing give $|A|=|\overline A|>0$. This survives both nonzero $a$ and arbitrary return period $q$.
\end{remark}

\subsection{The bridge and its critical-value spectrum}

Choose any interval with adjacent endpoints $u,r$, where $u$ repels and $r$ attracts under $Q$. Denote its open interior by $I$, and put
\[
 \lambda=Q'(u)>1,\qquad \sigma=\operatorname{sign}(r-u).
\]
The real map $Q$ carries $I$ onto itself, its forward iterates tend to $r$, and its inverse interval iterates tend to $u$.

\subsubsection{The repelling function and the bridge domain}
Let $L_0$ be the local inverse of the repelling Koenigs coordinate, normalized by $L_0(0)=u$ and $L_0'(0)=\sigma$. Its entire extension is
\begin{equation}\label{eq:poincare}
 L(z)=Q^N(L_0(z/\lambda^N)),\qquad L(\lambda z)=Q(L(z)).
\end{equation}
The local functional equation makes the first formula independent of sufficiently large $N$, and its discs of definition exhaust the plane. It is real and satisfies
\begin{equation*}
 L((0,\infty))\subset I.
\end{equation*}
Indeed, for large $N$, the local point $L_0(z/\lambda^N)$ lies between the two endpoints, and its forward iterates remain there.

\begin{theorem}[Singular values of a Poincar\'e function, known]
For a nonlinear entire map $H$ and a Poincar\'e function $L_H$ at a repelling fixed point,
\[
 S(L_H)=\mathscr P(H).
\]
In particular,
\begin{equation}\label{eq:L-covering}
 L:\mathbb C\setminus L^{-1}(\mathscr P(Q))
 \longrightarrow\mathbb C\setminus\mathscr P(Q)
\end{equation}
is a covering map.
\end{theorem}
This is \cite[Proposition 3.2(ii)]{MBP}. The assumptions of that paper's Section 3 allow any entire defining function, including the transcendental return map $Q$. A nonzero scaling of the argument of $L$ does not alter its singular values. Thus the normalization $L'(0)=\sigma$ causes no change in the theorem.

Let $\mathcal D$ be the connected component of $L^{-1}(\mathcal A_r(Q))$ containing the positive real axis, and define
\begin{equation}\label{eq:bridge}
 \mathcal K=\chi\circ L:\mathcal D\to\mathbb C.
\end{equation}
The full attracting basin is completely invariant under $Q$. Hence multiplication by $\lambda$ permutes the components of its inverse image under $L$, and the positive real axis selects a fixed component. Therefore
\begin{equation}\label{eq:bridge-dilation}
 \lambda\mathcal D=\mathcal D,\qquad
 \mathcal K(\lambda z)=\mu\mathcal K(z).
\end{equation}
The function $\mathcal K$ is nonconstant, and $0\notin\mathcal D$ because $L(0)=u$ is repelling.

\begin{lemma}[Finite boundary points obstruct holomorphic extension]\label{lem:natural-boundary}
For $\zeta\in\partial\mathcal D$, there is no disc $B$ about $\zeta$ and holomorphic $k_B$ on $B$ agreeing with $\mathcal K$ on a nonempty open subset of $B\cap\mathcal D$.
\end{lemma}
\begin{proof}
Suppose there is such an extension. Choose a small disc $W$ relatively compact in the agreement set and a connected open set $O\Subset B$ containing both $\zeta$ and $\overline W$. Let $J$ be the local inverse of the normalized attracting function $\chi_{0,\mathrm{loc}}$, with $J(0)=r$. Since $k_B$ is bounded on $O$, for every sufficiently large $n$ the function
\[
 R_n(z)=J(\mu^n k_B(z))
\]
is holomorphic on $O$ and tends uniformly to $r$. The compact set $L(\overline W)$ lies in the basin. For all sufficiently large $n$, its image by $Q^n$ lies in the local Koenigs neighborhood and
\[
 Q^n(L(z))=J(\mu^n\mathcal K(z))=R_n(z)\qquad(z\in W).
\]
Both $Q^n\circ L$ and $R_n$ are holomorphic on $O$, the former being entire. The identity theorem gives equality on $O$. Thus $Q^n(L(z))\to r$ for every $z\in O$. It follows that $O\subset L^{-1}(\mathcal A_r(Q))$. As $O$ is connected and meets $\mathcal D$, it is contained in $\mathcal D$, contradicting $\zeta\in\partial\mathcal D$.
\end{proof}

\begin{lemma}[Globalization of a local positive dilation]\label{lem:domain-symmetry}
Suppose $s,\nu>0$ and $\mathcal K(sz)=\nu\mathcal K(z)$ on a complex neighborhood of a positive real point. Then
\begin{equation*}
 s\mathcal D=\mathcal D,\qquad
 \mathcal K(sz)=\nu\mathcal K(z)\quad(z\in\mathcal D).
\end{equation*}
\end{lemma}
\begin{proof}
On $s\mathcal D$ define $k_s(w)=\nu\mathcal K(w/s)$. Let $U$ be the connected component of $s\mathcal D\cap\mathcal D$ containing the positive real axis. The local identity and the identity theorem give $k_s=\mathcal K$ on $U$. If $s\mathcal D$ is not contained in $\mathcal D$, take a path inside $s\mathcal D$ from that agreement component to a point outside $\mathcal D$. At its first exit, the germ of $k_s$ on a small disc supplies a holomorphic extension of $\mathcal K$ forbidden by Lemma~\ref{lem:natural-boundary}. Hence $s\mathcal D\subset\mathcal D$. The same argument applied to the local identity with $s^{-1},\nu^{-1}$ gives the reverse inclusion. Equality of the functions on the whole domain follows by the identity theorem.
\end{proof}

\subsubsection{Accessibility and the critical-value set}
\begin{lemma}[Avoiding a countable set]\label{lem:countable-avoidance}
If $U\subset\mathbb C$ is a domain and $E\subset U$ is countable, then any two points of $U\setminus E$ can be joined by a polygonal path in $U\setminus E$.
\end{lemma}
\begin{proof}
A path in $U$ between the two points is covered by a finite chain of overlapping discs compactly contained in $U$. Choose connecting points in successive overlaps outside $E$. In each disc, two chosen points can be joined by a broken line with one intermediate point avoiding the countable union of lines through either endpoint and a point of $E$. Such an intermediate point exists because a countable union of lines has planar measure zero. Both segments lie in the convex disc and avoid $E$. Concatenation proves the claim.
\end{proof}

\begin{proposition}[Two multiplicative critical-value orbits]\label{prop:bridge-critical-values}
For the single-valued function in \eqref{eq:bridge},
\begin{equation}\label{eq:exact-CV}
 \operatorname{CV}(\mathcal K)
 =\{A\mu^j:j\in\mathbb Z\}\ \cup\
   \{\overline A\mu^j:j\in\mathbb Z\},
 \qquad A\neq0.
\end{equation}
Here the critical-value set is the set of actual attained critical values, without adding asymptotic values or taking a closure.
\end{proposition}
\begin{proof}
Let $z\in\mathcal D$, $w=L(z)$, and $\mathcal K'(z)=0$. If $\chi'(w)=0$, choose $N$ so large that $Q^N(w)$ lies in a univalent local Koenigs neighborhood. By \eqref{eq:global-koenigs},
\[
 0=\chi'(w)=\mu^{-N}\chi_{0,\mathrm{loc}}'(Q^N(w))(Q^N)'(w).
\]
Thus $Q^j(w)=e\in\operatorname{Crit}(Q)$ for some $0\leq j<N$. Complete invariance gives $e\in\mathcal A_r(Q)$, so Proposition~\ref{prop:two-marked-values} gives
\[
 \mathcal K(z)=\chi(w)=\mu^{-j}\chi(e)\in\{A\mu^{-j},\overline A\mu^{-j}\}.
\]
If $L'(z)=0$, choose $N$ so large that $L'(z/\lambda^N)\neq0$. Differentiating \eqref{eq:poincare} gives
\[
 0=L'(z)=\lambda^{-N}(Q^N)'(L(z/\lambda^N))L'(z/\lambda^N).
\]
For some $0\leq j<N$, the point $e=Q^j(L(z/\lambda^N))$ is critical for $Q$, and $w=Q^{N-j}(e)$. Therefore $e\in\mathcal A_r(Q)$ and
\[
 \mathcal K(z)=\mu^{N-j}\chi(e)\in\{A\mu^{N-j},\overline A\mu^{N-j}\}.
\]
The chain rule $\mathcal K'=(\chi'\circ L)L'$ proves the inclusion of all critical values in the right-hand side of \eqref{eq:exact-CV}.

For the reverse inclusion, let $d\in U_r(Q)\cap\operatorname{Crit}(Q)$ be the captured critical point of Lemma~\ref{lem:phase-capture}. We have $\chi(d)=A$ and $d\notin\mathscr P(Q)$ by Proposition~\ref{prop:two-marked-values}. Choose $x_0\in I$ close to $u$ but outside the countable set $\mathscr P(Q)$, and take its positive local preimage $z_0$ under $L$. Since $I\subset U_r(Q)$, Lemma~\ref{lem:countable-avoidance} gives a path in
\[
 U_r(Q)\setminus\mathscr P(Q)
\]
from $x_0$ to $d$. The covering \eqref{eq:L-covering} lifts this path from $z_0$ to a finite point $z_d$ with $L(z_d)=d$. The lifted path remains in $L^{-1}(\mathcal A_r(Q))$, so $z_d\in\mathcal D$.

Differentiating $\chi Q=\mu\chi$ at $d$ gives $\chi'(d)=0$. Thus
\[
 \mathcal K(z_d)=A,\qquad \mathcal K'(z_d)=0.
\]
Conjugating the path gives a point with critical value $\overline A$ in the same component. Finally, \eqref{eq:bridge-dilation} and
\[
 \lambda\mathcal K'(\lambda z)=\mu\mathcal K'(z)
\]
show that $\lambda^jz_d\in\mathcal D$ is critical with value $A\mu^j$ for every $j\in\mathbb Z$, and similarly for $\overline A$. This proves equality.
\end{proof}

\subsection{Interval rigidity and the circle centralizer}
\begin{proposition}[Integral time on every adjacent interval]\label{prop:interval-rigidity}
Under the hyperbolic hypotheses, let $I$ have adjacent repelling and attracting endpoints $u,r$. Every increasing analytic diffeomorphism $g$ of $\overline I$, analytic and locally invertible at both endpoints, which commutes with $Q$, is $Q^k$ on $\overline I$ for a unique $k\in\mathbb Z$.
\end{proposition}
\begin{proof}
The endpoints are fixed. Put $s=g'(u)>0$ and $\nu=g'(r)>0$. In the two endpoint Koenigs coordinates, comparison of Taylor coefficients in the commuting equation gives
\begin{equation}\label{eq:endpoint-germs}
 g(L(z))=L(sz)\quad\text{near }0,\qquad
 \chi(g(w))=\nu\chi(w)\quad\text{near }r.
\end{equation}
Indeed, the equation $H(\lambda z)=\lambda H(z)$ forces $H(z)=H'(0)z$ because $\lambda^n\neq\lambda$ for $n\geq2$, and the same holds for $\mu$.

The second identity in \eqref{eq:endpoint-germs} extends along $I$ by real-analytic uniqueness, since $g(I)=I$ and $\chi$ is holomorphic near every point of $I$. Combining the identities near a small positive value of $z$ gives
\[
 \mathcal K(sz)=\nu\mathcal K(z).
\]
Lemma~\ref{lem:domain-symmetry} extends this identity to $\mathcal D$ and gives $s\mathcal D=\mathcal D$. Differentiation, in both directions, shows
\[
 \nu\operatorname{CV}(\mathcal K)=\operatorname{CV}(\mathcal K).
\]
Since $A\neq0$ belongs to the critical-value set, Proposition~\ref{prop:bridge-critical-values} gives
\[
 \nu A\in\{A\mu^j,\overline A\mu^j:j\in\mathbb Z\}.
\]
Taking absolute values and using $\nu>0$ yields
\begin{equation*}
 \nu|A|=|A|\mu^k,\qquad \nu=\mu^k
 \quad\text{for some }k\in\mathbb Z.
\end{equation*}
Thus $g$ and $Q^k$ have the same germ at $r$ in the attracting Koenigs coordinate. Negative iterates here are the analytic interval inverses. They are defined on $\overline I$ because $Q$ is a diffeomorphism there. The identity theorem gives $g=Q^k$ on the whole interval. Uniqueness follows from $\mu^k=\mu^{k'}\Rightarrow k=k'$.
\end{proof}

\begin{proof}[Proof of Theorem~\ref{thm:hyperbolic-rigidity}]
The interval assertion is Proposition~\ref{prop:interval-rigidity}. Let $g\in\Cent(f)$. It permutes the finite periodic set and preserves the multipliers of the return map. By Lemma~\ref{lem:unique-cycle}, the attracting points form a single $f$-orbit. Thus there is an integer $j$ such that $h=f^{-j}g$ fixes the circle point represented by $r$.

The orientation-preserving map $h$ permutes $\operatorname{Fix}(f^q)$ preserving cyclic order. An order-preserving permutation of a finite circularly ordered set is a cyclic shift. Since this permutation fixes one point, it is the identity. In particular $h$ fixes the adjacent repelling point $u$ as well.

Choose the real lift $H$ of $h$ which fixes $r$. It fixes the adjacent lift $u$ and preserves $I$. The circle commutation with $f^q$ implies that $HQ$ and $QH$ differ by an integer. Evaluating at $r$ makes that integer zero. Hence $HQ=QH$ as real lifts. Proposition~\ref{prop:interval-rigidity} gives $H=Q^k$ on $I$. Analytic uniqueness on the connected circle gives $h=f^{qk}$ globally, and therefore
\[
 g=f^{j+qk}.
\]
All iterates commute, which proves the reverse inclusion.
\end{proof}

\begin{proof}[Proof of Theorem~\ref{thm:rational-rigidity}]
For a rational rotation number $p/q$, the return lift $Q=F^q-p$ is not the identity, as noted at the beginning of Subsection~\ref{sec:phase-synchronization}. If some periodic point has return multiplier $1$, its nonidentity analytic return germ is parabolic. Theorem 4.3 of \cite{ACE} gives $\Cent(f)=\langle f\rangle$ in that case. Otherwise every return multiplier is positive and different from $1$, so Theorem~\ref{thm:hyperbolic-rigidity} applies.

Finally $f$ has infinite order. If $f^N=\operatorname{id}$ for $N\geq1$, the entire function $F^N$ agrees on $\mathbb R$ with a translation and hence is that translation everywhere. But $(F^N)'(c_+)=0$ by the chain rule, which is impossible for a translation. Thus distinct integer exponents give distinct circle maps.
\end{proof}

\begin{corollary}[Nonzero iterates and analytic roots in the hyperbolic case]
Under the hypotheses of Theorem~\ref{thm:hyperbolic-rigidity}, for every $N\in\mathbb Z\setminus\{0\}$,
\begin{equation}\label{eq:iterate-centralizers}
 \Cent(f^N)=\langle f\rangle.
\end{equation}
For $m\geq1$, the equation $h^m=f^N$ in $\Diff$ has a solution if and only if $m\mid N$. The solution is then unique and equals $f^{N/m}$. No nonzero iterate of $f$ is the time-one map of a real-analytic autonomous circle vector field.
\end{corollary}
\begin{proof}
If $g$ commutes with $f^N$, it commutes with $f^{qN}=(f^q)^N$. The fixed set of this last map is the periodic set of $f$, since a zero-rotation circle map has no periodic points other than its fixed points. The map $g$ preserves the attracting and repelling subsets for $f^q$, even when $N<0$, when both types are exchanged for its $N$th iterate. Choose $j$ so that $h=f^{-j}g$ fixes $r$. As in the preceding proof, $h$ fixes all periodic points.

In the Koenigs coordinate for $Q$ at $r$, the germ of $h$ commutes with $z\mapsto\mu^N z$. Since $\mu^N>0$ and $\mu^N\neq1$, this germ is a dilation and therefore also commutes with $Q$. Analytic uniqueness extends the latter commutation around the circle. Proposition~\ref{prop:interval-rigidity} then gives $h=f^{qk}$ for some integer $k$, and $g\in\langle f\rangle$. The opposite inclusion in \eqref{eq:iterate-centralizers} is immediate.

If $h^m=f^N$, the map $h$ commutes with $f^N$, hence $h=f^k$. Infinite order of $f$ gives $mk=N$. Conversely this equality constructs the stated solution. If a nonzero iterate $f^N$ were a time-one map of an analytic autonomous flow, its time-$1/m$ map would be an analytic $m$th root for every $m$. Choosing $m>|N|$ contradicts the divisibility condition.
\end{proof}

\section{Irrational rotations and the normalized commuting graph}
\label{sec:global-correspondences}
At irrational rotation numbers, the topological conjugacy to a rotation
identifies each commutant by its rotation number. For the nonlinearizable
case we then pass from the local graph of a commutant to a holomorphic
correspondence.

\subsection{Rotation numbers and the linearizable case}

Let \(f\in\Diff\) have irrational rotation number \(\alpha\in\R/\Z\). By Denjoy's theorem, as recalled in \cite{Herman,YoccozCircle}, there exists an orientation-preserving homeomorphism \(h:\T\to\T\) such that
\[
h\circ f\circ h^{-1}=R_\alpha,
\qquad R_\alpha(x)=x+\alpha.
\]

\begin{lemma}\label{lem:commuting-rotations}
If an orientation-preserving homeomorphism \(u:\T\to\T\) commutes with the irrational rotation \(R_\alpha\), then \(u\) is a rigid rotation.
\end{lemma}
\begin{proof}
Choose a lift \(\widetilde u:\R\to\R\) satisfying \(\widetilde u(x+1)=\widetilde u(x)+1\). The commutation relation implies that
\[
\widetilde u(x+\alpha)-\widetilde u(x)-\alpha
\]
is integer-valued and continuous, hence equal to an integer $k$. The periodic function $v(x)=\widetilde u(x)-x$ is bounded, whereas iteration gives
\[
 v(x+n\alpha)-v(x)=nk\qquad(n\in\mathbb Z).
\]
Thus $k=0$, and $v(x+\alpha)=v(x)$. Since the orbit of every point under an irrational rotation is dense, \(v\) is constant. Hence \(u=R_\beta\) for some \(\beta\in\T\).
\end{proof}

\begin{theorem}[Centralizer embedding]
Let \(f\in\Diff\) have irrational rotation number. The map
\[
\rot_f:\Cent(f)\longrightarrow\T,
\qquad G\longmapsto\rot(G),
\]
is an injective group homomorphism. In particular, if
\[
\Gamma(f):=\{\rot(G):G\in\Cent(f)\}\subset\T,
\]
then \(\Cent(f)\) is isomorphic to the additive subgroup \(\Gamma(f)\) of \(\T\).
\end{theorem}
\begin{proof}
Conjugate topologically by the Denjoy conjugacy \(h\). If \(G\in\Cent(f)\), then \(u=hGh^{-1}\) commutes with \(R_\alpha\). Lemma \ref{lem:commuting-rotations} gives \(u=R_\beta\), where \(\beta=\rot(G)\). If \(G_1,G_2\in\Cent(f)\), their conjugates are rotations, so
\[
h(G_1G_2)h^{-1}=R_{\rot(G_1)}R_{\rot(G_2)}
=R_{\rot(G_1)+\rot(G_2)}.
\]
This proves the homomorphism property.

If \(\rot(G)=0\), then \(hGh^{-1}=R_0=\operatorname{id}\), and hence \(G=\operatorname{id}\). Thus the homomorphism is injective.
\end{proof}

\begin{corollary}[The linearizable centralizer]\label{cor:centralizer-forms}
If $f=\varphi^{-1}R_\alpha\varphi$ with $\varphi\in\Diff$ and
$\alpha$ irrational, then
\[
 \Cent(f)=\{\varphi^{-1}R_t\varphi:t\in\mathbb T\}.
\]
\end{corollary}
\begin{proof}
Each displayed map is analytic and commutes with $f$. Conversely,
if $g\in\Cent(f)$, then $\varphi g\varphi^{-1}$ commutes with
$R_\alpha$ and is a rotation by Lemma~\ref{lem:commuting-rotations}.
\end{proof}

\subsection{Complex geometry of irrational Arnold maps}

Under the covering map \(w=e^{2\pi i z}\), the complexification of \eqref{eq:Arnold-lift} induces
\begin{equation}\label{eq:complexified}
f_{a,b}(w)=e^{2\pi i a}w\exp\!\left(\pi b\left(w-w^{-1}\right)\right),
\qquad w\in\C^*.
\end{equation}
It preserves the unit circle and commutes with the reflection
\[
\sigma(w)=\frac{1}{\overline w}.
\]
Its critical points are the two solutions of
\[
1+\pi b(w+w^{-1})=0.
\]
For \(0<b<(2\pi)^{-1}\), these are two distinct real points, one in \((-1,0)\) and the other its reciprocal. This two-critical-point geometry is central to the parabolic rigidity argument of \cite{ACE}.

\begin{theorem}[Geyer: the Julia set is the whole punctured plane]
\label{thm:Geyer-full-Julia}
Let \(f_{a,b}\) be the complexified Arnold map with \(0<b<(2\pi)^{-1}\), irrational rotation number, and no analytic linearization on the unit circle. Then
\[
J(f_{a,b})=\mathbb C^*.
\]
In particular, the unit circle is contained in the postcritical set of \(f_{a,b}\), in the sense that every point of the unit circle is an accumulation point of the forward orbit of the two critical points.
\end{theorem}

\begin{proof}
The Julia-set assertion is Theorem 4.3 of Geyer \cite{Geyer}. The postcritical assertion follows from Lemma 4.6 in the same paper: if the unit circle is contained in the Julia set, then it is contained in the closure of the postcritical set. The complex Arnold map has exactly two critical points and no asymptotic values in \(\mathbb C^*\), so its postcritical set is the closure of the forward orbits of those two critical points.
\end{proof}

\begin{remark}[The irrational proof requires a different mechanism]
Theorem~\ref{thm:Geyer-full-Julia} concerns irrational, nonlinearizable parameters. The attracting basin and repelling real endpoint used in Section~\ref{sec:rational-centralizers} are absent there. In particular, neither the single-valued basin function $\chi$ nor the component $\mathcal D$ in that proof is supplied by postcritical accumulation alone. The nonlinearizable irrational centralizer cannot be classified by simply substituting a dense critical orbit into the hyperbolic rational proof.
\end{remark}

\subsection{Construction and uniformization of the commuting graph}
For a nonlinearizable irrational parameter, Inou's graph construction
\cite[Theorem 2]{InouLocal} provides a global holomorphic correspondence
without assuming single-valued continuation of the commutant on the
original punctured plane. An invariant-circle argument determines the
uniformizing surface. Ng's classification of certain commuting entire
functions \cite{Ng2001} then gives a finite-fiber criterion for an
integer iterate. An extra commutant requires both projections to have essential
singularities at both ends. We exclude that alternative by finite critical fibers,
equivariant common-right-factor extraction, and a fixed-depth termination
argument in Theorems~\ref{thm:finite-peeling} and
\ref{thm:irrational-nonlinearizable-rigidity}.

\begin{lemma}[Invariant analytic circles on hyperbolic surfaces]
\label{lem:hyperbolic-surface-circle}
Let $X$ be a hyperbolic Riemann surface and $A:X\to X$ a holomorphic map.
Suppose $K\subset X$ is an embedded real-analytic circle and $A|_K$ is an
orientation-preserving real-analytic diffeomorphism of $K$ onto itself.
Then $A|_K$ is analytically conjugate to a rigid rotation.
\end{lemma}
\begin{proof}
Write $ds_X$ for the Poincar\'e metric of $X$. Schwarz--Pick gives
\[
 \|DA(x)\|_X\le1\qquad(x\in X).
\]
Since $A|_K$ parametrizes $K$ once, change of variables along $K$ gives
\[
 \int_K\|DA(x)\|_X\,ds_X(x)=\operatorname{length}_X(K)
 =\int_K1\,ds_X(x).
\]
The integrand $1-\|DA(x)\|_X$ is nonnegative and continuous on $K$,
so it vanishes identically. Thus $(A|_K)^*ds_X=ds_X$.
For an analytic parametrization $\iota:\mathbb T\to K$, write
\[
 \iota^*ds_X=\rho(t)\,dt,\qquad \rho(t)>0.
\]
The Poincar\'e metric is real analytic, so $\rho$ is real analytic.
The analytic circle coordinate
\[
 \Theta(t)=\frac{\int_0^t\rho(s)\,ds}{\int_0^1\rho(s)\,ds}
 \pmod1
\]
therefore conjugates $\iota^{-1}A\iota$ to an orientation-preserving
Lebesgue-length isometry, hence to a rotation.
\end{proof}

\begin{lemma}[The canonical surface of image germs]
\label{lem:canonical-image-germ-surface}
Let $f:\mathbb C^*\to\mathbb C^*$ be nonconstant and holomorphic.
Let $U\subset\mathbb C^*$ be a connected open domain, and let
$h_0=\operatorname{id},h_1,\ldots,h_{r-1}$ be nonconstant
holomorphic maps on $U$. Put
\[
 \Phi_0=(h_0,\ldots,h_{r-1}),\qquad
 \mathcal F=(f,\ldots,f),\qquad \Phi_n=\mathcal F^n\Phi_0.
\]
Suppose there is a nonempty open $U'\subset U$ such that
$f(U')\subset U$ and $\mathcal F\Phi_0=\Phi_0 f$ on $U'$.
There is a connected Riemann surface $X$, holomorphic maps
$A:X\to X$ and $\Phi=(\pi_0,\ldots,\pi_{r-1}):X\to(\mathbb C^*)^r$,
and an open embedding $\iota:U\to X$, such that
\[
 \Phi A=\mathcal F\Phi,\qquad \Phi\iota=\Phi_0,
 \qquad A\iota=\iota f\quad\hbox{on }U'.
\]
Every point of $X$ has a finite-stage parametrization by some
$\Phi_n$. The map $\Phi$ is primitive on every local image branch,
and two distinct points of $X$ never represent the same
image-curve germ at the same ambient point.

If $U$ and all the data are invariant under circle reflection,
then that reflection lifts to an antiholomorphic involution of $X$
commuting with $A$. In particular, if $\mathbb S^1\subset U'$
and all $h_j$ preserve $\mathbb S^1$, the embedded circle
$\iota(\mathbb S^1)$ is fixed pointwise by this involution.
\end{lemma}
\begin{proof}
This gives an explicit image-germ realization of the normalization
in \cite[Theorem~2]{InouLocal}. For $n\ge0$ and $z\in U$, the
nonconstant holomorphic parametrization $\Phi_n$ determines an
irreducible analytic curve germ $C_{n,z}$ at $\Phi_n(z)$.
Define $X$ to be the set of pairs
\[
 x=(w,C),\qquad w=\Phi_n(z),\quad C=C_{n,z}
\]
arising in this way, with equal pairs identified.

We specify the local charts, including their topology. Fix such a
point and take a primitive local normalization
$\psi:D\to(\mathbb C^*)^r$ of its curve germ, with $\psi(0)=w$.
After shrinking, $\psi$ is injective on $D$. The original
parametrization factors locally as
\[
 \Phi_n=\psi\circ\theta,
\]
where $\theta$ is a nonconstant holomorphic disk map with
$\theta(z)=0$. In local coordinates $\theta$ is a positive integer
power. Thus we can shrink the disks so that $\theta$ maps its
source onto $D$. It follows that every point
\[
 j_\psi(s)=\bigl(\psi(s),[\psi(D)]_{\psi(s)}\bigr),\qquad s\in D,
\]
belongs to $X$. Here the brackets denote the image germ belonging
to this branch. The maps $j_\psi$ are injective. When two such
charts represent the same point, uniqueness of the normalization
of an irreducible curve germ gives biholomorphic transition maps
on smaller disks. Their images therefore form a compatible basis
for a one-dimensional complex-manifold topology on $X$.

This topology is Hausdorff. Points with different ambient values
are separated using disjoint ambient neighborhoods. For two
distinct curve germs at the same value $w$, choose representatives
in a common sufficiently small ambient neighborhood. Distinct
irreducible curve germs have isolated intersection, so this
neighborhood can be shrunk until their only possible intersection
is $w$. Their germ-chart neighborhoods are disjoint in $X$, because
the two germs at $w$ are different. This argument concerns two
fixed branches and makes no assertion of local finiteness for the
whole saturated image.

For each $n$, the map
\[
 \iota_n:U\to X,\qquad
 \iota_n(z)=(\Phi_n(z),C_{n,z})
\]
is holomorphic and open. In the above charts it is precisely the
nonconstant map $\theta$. The sets $\iota_n(U)$ cover $X$.
If $\{B_m\}_{m\ge1}$ is a countable basis of $U$, the open sets
$\iota_n(B_m)$, for $n\ge0$ and $m\ge1$, form a countable basis
of $X$: lift a point of any prescribed open set to one of the
stage maps and choose $B_m$ inside its open inverse image.
Hence $X$ is second countable.

The ambient-value map $\Phi:X\to(\mathbb C^*)^r$ is holomorphic,
and its expression in each chart is the primitive normalization
$\psi$. This proves local primitivity. Global image-germ
uniqueness follows from the definition of the points of $X$.
Each point is represented by a finite stage by construction.
More precisely, if $x=\iota_n(z)$ and $d=e_{\iota_n}(z)$, then
\[
 d\,e_{\pi_j}(x)=e_{f^n\circ h_j}(z)\qquad(0\le j<r).
\]

Define
\[
 A(w,C)=(\mathcal F(w),\mathcal F_*C),
\]
where $\mathcal F_*C$ is the analytic image germ. The restriction
of $\mathcal F$ to each occurring branch is nonconstant, and
$\mathcal F_*C_{n,z}=C_{n+1,z}$, so this definition is independent
of the representative and takes values in $X$. In primitive
normalization coordinates the map $\mathcal F\psi$ factors through
the target normalization by a nonconstant holomorphic disk map.
This proves that $A$ is holomorphic, including at branched points,
and gives $A\iota_n=\iota_{n+1}$ and $\Phi A=\mathcal F\Phi$.

Since the first coordinate of $\Phi_0$ is the identity, $\iota_0$
is an open holomorphic embedding. Set $\iota=\iota_0$.
The assumed identity on $U'$ gives
\[
 \iota_{n+1}(z)=\iota_n(f(z))\quad(z\in U').
\]
Thus consecutive connected sets $\iota_n(U)$ and
$\iota_{n+1}(U)$ intersect. Their union $X$ is connected, and
the case $n=0$ gives the asserted local dynamics.

Finally let $\sigma(z)=1/\overline z$ and let $\Sigma$ be its
coordinatewise action. Under the reflection hypotheses, the map
\[
 (w,C)\longmapsto(\Sigma(w),\Sigma_*C)
\]
preserves $X$, is antiholomorphic in normalization charts, and is
an involution commuting with $A$. It sends $\iota(z)$ to
$\iota(\sigma(z))$, which proves the assertion about the circle.
\end{proof}

\begin{proposition}[Parabolic type of the commuting graph normalization]
\label{prop:commuting-graph-parabolic}
Let $f=f_{a,b}:\mathbb C^*\to\mathbb C^*$ be the complex Arnold map,
whose circle restriction has irrational rotation number and is not
analytically linearizable. Let $h$ be an analytic circle commutant.
Apply the graph normalization of \cite[Theorem 2]{InouLocal} to a sufficiently
thin annular extension of $h$ and the product map $(f,f)$.
Then the resulting connected Riemann surface $X$ is conformally equivalent
to $\mathbb C^*$. It carries holomorphic maps
\[
 A:X\to X,\qquad \pi_0,\pi_1:X\to\mathbb C^*,\qquad
 \pi_j\circ A=f\circ\pi_j\quad(j=0,1),
\]
and an embedded real-analytic circle $K\subset X$ on whose neighborhood
$\pi_0$ is univalent and $\pi_1=h\circ\pi_0$.
The restrictions of $\pi_0$ and $\pi_1$ to $K$ are analytic
orientation-preserving diffeomorphisms onto $\mathbb S^1$, and
$A|_K$ is analytically conjugate to $f|_{\mathbb S^1}$.
The uniformization can be chosen so that $K=\mathbb S^1$, both projections
commute with $\sigma(z)=1/\overline z$, and $A\sigma=\sigma A$.
Both projections and $A$ then induce multiplication by $1$ on fundamental
groups. This last assertion
is a topological winding statement and does not assert finite fibers or
properness of either projection.
\end{proposition}
\begin{proof}
Choose a connected reflection-invariant annulus $U_0$ about $\mathbb S^1$ on which $h$ is
holomorphic and univalent, with image $U_1$. A smaller annulus $U_0'$ satisfies
\[
 f(U_0')\subset U_0,\qquad h\circ f=f\circ h\quad\text{on }U_0'.
\]
The hypotheses of \cite[Theorem 2(3)]{InouLocal} hold with
$R_0=R_1=\mathbb C^*$ and both defining maps equal to $f$.
Use the explicit canonical image-germ realization of
Lemma~\ref{lem:canonical-image-germ-surface}. It supplies the
connected normalization $X$, its holomorphic dynamics $A$, the
projections $\pi_j$, and an embedded initial graph chart
$U\subset X$ with $\pi_0:U\to U_0$ biholomorphic.
Let
\[
 K=(\pi_0|_U)^{-1}(\mathbb S^1).
\]
The local commuting identity identifies the lifted dynamics near $K$ with
$f$ in this chart, so $A(K)=K$ and
\[
 \pi_0|_K\circ A|_K=f|_{\mathbb S^1}\circ\pi_0|_K.
\]
If $X$ were hyperbolic, Lemma~\ref{lem:hyperbolic-surface-circle} would
analytically linearize $A|_K$ and hence $f|_{\mathbb S^1}$, a contradiction.

Uniformization therefore leaves the sphere, the plane, the punctured plane,
and compact complex tori. A holomorphic map from a compact Riemann surface
to $\mathbb C^*$ is constant, which excludes the sphere and the tori.
If $X$ were the plane, every closed loop in $X$ would be null-homotopic.
Its image under $\pi_0$ would then have winding number zero about $0$,
whereas $\pi_0(K)=\mathbb S^1$ has winding number one. This excludes
the plane. Consequently $X\cong\mathbb C^*$.

We verify that the reflection also globalizes on the normalized surface.
The circle-real extensions satisfy
\[
 f\sigma=\sigma f,\qquad h\sigma=\sigma h.
\]
Thus $U_1=h(U_0)$ is reflection-invariant. The antiholomorphic involution
\[
 \Sigma(z,w)=(\sigma(z),\sigma(w))
\]
preserves the initial graph and every one of its forward images under
$(f,f)$. In Lemma~\ref{lem:canonical-image-germ-surface}, $\Sigma$ acts
on the canonical points by sending each image-curve germ to its
reflected germ. Its expression in primitive normalization coordinates
is antiholomorphic. Hence it induces an antiholomorphic involution
$\sigma_X$ of $X$.
In particular,
\[
 \pi_j\sigma_X=\sigma\pi_j\quad(j=0,1),\qquad
 \sigma_X|_K=\operatorname{id}.
\]
The maps $A\sigma_X$ and $\sigma_X A$ agree on the initial annular chart
near $K$, hence on $X$ by the identity theorem.

In a conformal coordinate $X\cong\mathbb C^*$, an antiholomorphic
automorphism has the form $z\mapsto a\overline z$ or $z\mapsto a/\overline z$.
The former has no compact fixed oval. Since $\sigma_X$ fixes the embedded
compact circle $K$ pointwise, it has the latter form with $a>0$, and
its fixed locus is $|z|=\sqrt a$. The circle $K$ equals this fixed locus.
After scaling the coordinate, $K=\mathbb S^1$ and $\sigma_X=\sigma$.
If necessary, replace the coordinate by its reciprocal so that
$\pi_0|_K$ is orientation-preserving in the standard circle orientation.

An embedded essential circle in $\mathbb C^*$ represents either generator
of its fundamental group. Orient that generator by $K$. The restrictions
$\pi_0|_K$, $\pi_1|_K$, and $A|_K$ all have degree one, which gives the
asserted induced maps on fundamental groups. No covering assertion follows:
a holomorphic map of $\mathbb C^*$ of topological degree one may still
have infinite fibers and singular inverse branches.
\end{proof}

\begin{remark}[The precise globalization supplied by the construction]
The normalized surface represents the forward-saturated graph
\[
 \bigcup_{n\ge0}(f,f)^n\{(z,h(z)):z\in U_0\}.
\]
It is not asserted to be the maximal analytic continuation surface of $h$.
In particular, neither projection is asserted to be a covering or a proper
map, and $h$ itself has not been extended as a holomorphic self-map of
$\mathbb C^*$. The assumptions of Inou's Theorem 2 are verified here for
arbitrary Riemann surfaces $R_0=R_1=\mathbb C^*$ and their globally
holomorphic self-maps $f$. That theorem does not require a fixed point or
a polynomial-like restriction. Such extra hypotheses are used in his
Theorem 1, which is not being invoked.
\end{remark}

\subsection{Rigidity of globally holomorphic commutants}

The distinction between a local holomorphic extension and a holomorphic
map on all of $\mathbb C^*$ is decisive.  In the latter class the
centralizer can already be classified, with no arithmetic hypothesis.
The result below is an application of Ng's entire-function theorem,
not a continuation theorem for circle diffeomorphisms.

\begin{proposition}[Globally holomorphic extensions]\label{prop:global-holomorphic-centralizer}
Let $f=f_{a,b}$ be the complex Arnold map in
\eqref{eq:complexified}, with $a\in\mathbb R$ and
$0<b<(2\pi)^{-1}$.  Suppose that $H:\mathbb C^*\to\mathbb C^*$ is
holomorphic, its restriction $h$ to the unit circle is an
orientation-preserving analytic diffeomorphism, and $hf=fh$ on that
circle.  Then
\[
 H=f^n\qquad\text{for some }n\in\mathbb Z_{\ge0}.
\]
Conversely, every nonnegative iterate has these properties.
\end{proposition}

\begin{proof}
We first verify the hypotheses of Ng's theorem for the entire lift
$F(z)=z+a+b\sin(2\pi z)$.  Put
\[
 \kappa=2\pi b\in(0,1),\qquad
 \eta=\operatorname{arcosh}(\kappa^{-1})>0.
\]
The critical points and their values are
\begin{align*}
 c_{k,\pm}&=k+\tfrac12\pm\frac{i\eta}{2\pi},\\
 F(c_{k,\pm})&=k+a+\tfrac12
       \pm\frac{i}{2\pi}(\eta-\tanh\eta),\qquad k\in\mathbb Z.
\end{align*}
All critical points are simple.  Also
$\eta-\tanh\eta>0$, since this expression vanishes at zero and has
derivative $\tanh^2\eta>0$ for $\eta>0$.  Thus the critical values in
the displayed two horizontal lattices are pairwise distinct.
In particular, for each $v\in\mathbb C$ the simultaneous equations
$F(z)=v$ and $F'(z)=0$ have at most one solution.

The function $F$ has order one.  Since its derivative has infinitely
many zeros and each critical-value fiber is finite, Ozawa's criterion
\cite[Theorem~1]{Ozawa1975} makes $F$ left-prime in the entire sense:
in a decomposition $F=U\circ V$ with $U,V$ entire and $V$
transcendental, $U$ must be affine.
Furthermore, $F$ cannot have the form $J\circ Q$ with $J$ a periodic
entire function and $Q$ a polynomial.  Indeed, a nonconstant periodic
entire function has order at least one: the zeros of
$J-J(z_0)$ include a nontrivial arithmetic progression.
If $\deg Q\ge2$, the order of $J\circ Q$ is at least two, a
contradiction.  If $\deg Q=1$, then $F$ would be periodic.
But $F(z+T)=F(z)$ would, by comparing the coefficients of
$e^{2\pi iz}$ and $e^{-2\pi iz}$, imply $e^{2\pi iT}=1$.
The remaining constant term would then imply $T=0$.

Consequently $F$ meets all five hypotheses of
\cite[Theorem~1]{Ng2001}: the preceding exclusion of a periodic
left factor after a polynomial, left-primeness, at least two critical
points, a uniform bound on critical points in each critical-value
fiber, and a uniform bound on their multiplicities.  Here the last
two bounds are both one.  Ng's theorem therefore says that every
nonlinear entire $G$ commuting with $F$ has the form
\begin{equation}\label{eq:Ng-Arnold-lift}
 G=cF^n+d
\end{equation}
for some integer $n\ge1$, some root of unity $c$, and some
$d\in\mathbb C$.

We now obtain such an entire lift from $H$.  Since
$z\mapsto H(e^{2\pi iz})$ is nonvanishing and entire, it has an
entire logarithm, giving an entire $G$ with
\[
 H(e^{2\pi iz})=e^{2\pi iG(z)}.
\]
The degree-one condition on the circle gives $G(z+1)=G(z)+1$,
and $G$ maps $\mathbb R$ to $\mathbb R$, with strictly positive
derivative there.  The circle commutation identity extends
holomorphically to $\mathbb C^*$, and hence
\[
 F\circ G=G\circ F+\ell\qquad(\ell\in\mathbb Z).
\]
In fact $\ell=0$.  To see this without selecting a preferred lift,
iteration gives $F^mG=GF^m+m\ell$ on $\mathbb R$.  Fix $x\in\mathbb R$.
Because $G(y)-y$ is bounded on $\mathbb R$, and because monotonicity
and integer equivariance bound
$F^m(G(x))-F^m(x)$ independently of $m$, the quantity
\[
 m\ell=F^m(G(x))-G(F^m(x))
\]
is bounded independently of $m$.  Thus $\ell=0$.

If $G$ is nonlinear, apply \eqref{eq:Ng-Arnold-lift}.
Integer equivariance of $G$ and $F^n$ gives $c=1$.
Commutation then gives
\[
 F(F^n(z)+d)=F(F^n(z))+d.
\]
The open mapping theorem and the identity theorem yield
$F(w+d)=F(w)+d$ for every $w\in\mathbb C$.
Comparing the two exponential terms in the sine gives
$e^{2\pi id}=1$, so $d\in\mathbb Z$.  Therefore $H=f^n$.
If $G$ is affine, integer equivariance gives $G(z)=z+d$ directly, and
the same commutation argument gives $d\in\mathbb Z$, hence
$H=\operatorname{id}$.  These cases exhaust the possibilities.
The converse follows immediately from the definition of $f$.
\end{proof}

\begin{lemma}[A finite fiber forces a projection to be proper]\label{lem:finite-fiber-projection}
Let $\pi:\mathbb C^*\to\mathbb C^*$ be holomorphic and induce
$+1$ on the fundamental group.  If $\pi^{-1}(v)$ is finite for even
one $v\in\mathbb C^*$, then $\pi(w)=cw$ for some
$c\in\mathbb C^*$.  Thus either $\pi$ is an automorphism, or every
fiber over $\mathbb C^*$ is infinite.
\end{lemma}
\begin{proof}
If either puncture were an essential singularity, the great Picard
theorem, with the omitted value zero, would make every nonzero
finite value occur infinitely often in each punctured neighborhood
of that puncture.  The hypothesis excludes this at both punctures.
Hence $\pi$ extends meromorphically across zero and infinity.
Its zeros and poles are supported on those two points, so
$\pi(w)=cw^d$ for some integer $d$.  The induced map on the
fundamental group is multiplication by $d$, and therefore $d=1$.
\end{proof}

\begin{remark}[What the global-extension result does not prove]
Proposition~\ref{prop:global-holomorphic-centralizer} does not assert
that a circle commutant extends holomorphically to $\mathbb C^*$.
For example, negative iterates are valid analytic circle commutants,
but cannot have such an extension.  In a global correspondence
model, the existence of holomorphic projections is likewise not
the existence of a global inverse projection.  If one projection
has degree one on the fundamental group but is nonproper,
Lemma~\ref{lem:finite-fiber-projection} says precisely that all of
its fibers are infinite. Eliminating this alternative requires
the additional fixed-source factorization argument below.
\end{remark}

\begin{theorem}[The infinite-fiber alternative for extra commutants]

Let $f$ be an irrational, analytically nonlinearizable Arnold circle map,
and let $(A,\pi_0,\pi_1)$ be the reflection-symmetric punctured-plane
model of Proposition~\ref{prop:commuting-graph-parabolic} for $h\in\Cent(f)$.
If either projection has a finite fiber over even one point of $\mathbb C^*$,
then $h\in\langle f\rangle$.
Consequently, if $h\notin\langle f\rangle$, both $\pi_0$ and $\pi_1$
have essential singularities at both $0$ and $\infty$. Every nonzero value
has infinitely many preimages under each projection in every punctured
neighborhood of either end.
\end{theorem}
\begin{proof}
If $\pi_0^{-1}(v)$ is finite, Lemma~\ref{lem:finite-fiber-projection}
gives $\pi_0(z)=c_0z$. Circle preservation gives $|c_0|=1$. Define
\[
 H=\pi_1\circ\pi_0^{-1}:\mathbb C^*\longrightarrow\mathbb C^*.
\]
Then $H|_{\mathbb S^1}=h$, and the two semiconjugacy identities give
\[
 Hf=\pi_1 A\pi_0^{-1}=f\pi_1\pi_0^{-1}=fH.
\]
Proposition~\ref{prop:global-holomorphic-centralizer} yields $h=f^n$
for an integer $n\ge0$.
If instead a fiber of $\pi_1$ is finite, apply the same argument to
$\pi_0\pi_1^{-1}$, whose restriction is $h^{-1}$. This gives
$h=f^{-n}$ for some $n\ge0$.

Now suppose $h\notin\langle f\rangle$. Neither projection can be
meromorphic at both ends, since the monomial argument in
Lemma~\ref{lem:finite-fiber-projection} would make it a rotation.
Each projection commutes with $\sigma(z)=1/\overline z$.
Meromorphic extendibility at one end would therefore imply meromorphic
extendibility at the other. Thus both ends of both projections are
essential. The great Picard theorem, with zero omitted, gives the stated
infinite-fiber conclusion at each end separately.
\end{proof}

\begin{remark}[Finite fibers and critical fibers]
The winding number of a projection, full Julia set, and the number of
critical points of $f$ do not imply a finite projection fiber.
The final argument instead bounds the critical fibers of $A$, and then
uses Ng's common-right-factor theorem for a semiconjugacy. The
globally commuting theorem alone does not classify arbitrary
semiconjugacies $\pi A=f\pi$.
\end{remark}

\section{Ramification, asymptotic values, and critical recurrence}
\label{sec:ramification}
For the normalized graph, we trace the critical values of its projections
along the postcritical orbit of the Arnold map. We then study the
asymptotic values and critical orbits of the source dynamics. This gives
a criterion that rules out an extra commutant when both projections have finitely many critical values.

\subsection{Ramification and postcritical prefixes}

\begin{lemma}[Ramification under a primitive finite tuple]

Let $X$ be a Riemann surface, let $A:X\to X$ and
$\pi_0,\ldots,\pi_{r-1}:X\to\mathbb C^*$ be nonconstant holomorphic
maps, and suppose $f\pi_j=\pi_jA$, where every critical point of
$f:\mathbb C^*\to\mathbb C^*$ is simple.
If the tuple $\Phi=(\pi_0,\ldots,\pi_{r-1})$ is a primitive
parametrization of its image germ at $x\in X$, then
$e_A(x)\in\{1,2\}$.  If $e_A(x)=2$, then
\begin{enumerate}[label=\textup{(\roman*)}]
\item $e_{\pi_j}(x)$ is even whenever $\pi_j(x)\notin\operatorname{Crit}(f)$.
\item for at least one index $j$, the point $\pi_j(x)$ belongs to
$\operatorname{Crit}(f)$ and $e_{\pi_j}(x)$ is odd.
\end{enumerate}
\end{lemma}
\begin{proof}
Primitivity means that $\Phi$ is generically injective on a sufficiently
small coordinate disk about $x$.  This is a property of a
normalization parametrization, not a gcd assertion about its leading
multiplicities.

Write $m=e_A(x)$ and choose local coordinates $t$ at $x$ and $s$ at
$A(x)$ in which $A$ is $s=t^m$.  For each $j$, choose local source
and target coordinates for $f$ at $\pi_j(x)$ and $f(\pi_j(x))$ in
which its germ is $u\mapsto u^{\epsilon_j}$, where
$\epsilon_j=e_f(\pi_j(x))\in\{1,2\}$.
The identities $f\pi_j=\pi_jA$ then become
\[
 U_j(t)^{\epsilon_j}=V_j(t^m),
\]
where $U_j$ and $V_j$ are nonconstant holomorphic germs vanishing at
zero.  For any $m$th root of unity $\omega$, this implies
\[
 U_j(\omega t)=\chi_j(\omega)U_j(t),\qquad
 \chi_j(\omega)^{\epsilon_j}=1.
\]
Indeed, the quotient is a holomorphic function on a punctured disk
with values in a finite set, so it is constant.  Since
$\epsilon_j\in\{1,2\}$, it follows that
$U_j(\omega^2t)=U_j(t)$ for every $j$.
Changing back to the original coordinate values gives
$\Phi(\omega^2t)=\Phi(t)$.
Primitivity of $\Phi$ implies $\omega^2=1$.  Taking $\omega$ primitive
of order $m$ proves $m\mid2$.

If $m=2$, then $U_j(-t)=U_j(t)$ for every regular coordinate
$\epsilon_j=1$, proving (i).  If all critical coordinates also had
the plus sign, the full tuple would be even, contrary to
primitivity.  Thus at least one critical coordinate has
$U_j(-t)=-U_j(t)$, and its vanishing order is odd.  This gives (ii).
\end{proof}

\begin{corollary}[Simple ramification and postcritical support]
\label{cor:cyclic-simple-ramification}
Let $f$ be an irrational, analytically nonlinearizable Arnold map, and
consider its canonical normalized commuting pair. Put
\[
 \mathcal P^+(f)=\bigcup_{n\ge1}f^n(\operatorname{Crit}(f)).
\]
Neither $f$ nor the induced dynamics $A$ has a forward relation between
critical points. For every $n\ge1$, every $w\in\mathbb C^*$, every point $x$ of the
normalized surface, and every coordinate projection, one has
\[
 e_{f^n}(w)\le2,\qquad e_{A^n}(x)\le2,\qquad
 e_{\pi_j}(x)\le2,\qquad
 \operatorname{CV}(\pi_j)\subset\mathcal P^+(f).
\]
In particular, each projection is unramified over
$\operatorname{Crit}(f)$.
\end{corollary}
\begin{proof}
Write the two critical points of $f$ as $c$ and $\sigma(c)$, where
$\sigma(w)=1/\overline w$. If $f^n(c)=c$ for some $n\ge1$, then
$c$ belongs to a superattracting cycle. If instead
$f^n(c)=\sigma(c)$, the identity $f\sigma=\sigma f$ gives
$f^n(\sigma(c))=c$, so $c$ again belongs to a superattracting cycle.
The same argument starts with $\sigma(c)$. Both possibilities contradict
$J(f)=\mathbb C^*$ from Theorem~\ref{thm:Geyer-full-Julia}.
Thus
\[
 \mathcal P^+(f)\cap\operatorname{Crit}(f)=\varnothing.
\]
Every orbit meets the simple critical set at most once. The local-degree
chain rule therefore gives $e_{f^n}(w)\le2$ for all $w$ and $n$.

By Lemma~\ref{lem:canonical-image-germ-surface}, a given point $x$
has a finite-stage parametrization near an initial point $z$ by
$(f^n(z),f^n(h(z)))$. Both initial coordinates are univalent.
If $d$ is the local degree of this parametrization into the
normalization, then
\[
 d\,e_{\pi_j}(x)
 =e_{f^n\circ h^j}(z)=e_{f^n}(h^j(z))\le2.
\]
Consequently $e_{\pi_j}(x)\le2$. If it equals two, then $n\ge1$ and
some $0\le k<n$ satisfies $f^k(h^j(z))=c'$ with
$c'\in\operatorname{Crit}(f)$. Hence
\[
 \pi_j(x)=f^n(h^j(z))=f^{n-k}(c')\in\mathcal P^+(f).
\]
This proves the critical-value inclusion with the actual forward
orbit, without taking its closure. It also proves that $\pi_j$ is
unramified over both critical points of $f$.

For $n\ge1$ the semiconjugacy gives
\[
 e_{A^n}(x)e_{\pi_j}(A^n(x))
 =e_{f^n}(\pi_j(x))e_{\pi_j}(x).
\]
If $e_{\pi_j}(x)=1$, the right-hand side is at most two.
If $e_{\pi_j}(x)=2$, then $\pi_j(x)\in\mathcal P^+(f)$, whose
forward orbit avoids $\operatorname{Crit}(f)$, so the right-hand side
is again two. Thus $e_{A^n}(x)\le2$. A forward relation between two
critical points of $A$ would instead give a local degree at least four
for a suitable iterate, which is impossible.

\end{proof}

\begin{remark}
This local ramification bound does not bound the number of critical
points of $A$. A projection with
essential singularities at both ends has infinitely many preimages of
each critical point of $f$. A separate argument is therefore required
to bound critical fibers of $A$, as supplied by
Lemma~\ref{lem:canonical-finite-critical-fibers} below.
\end{remark}

\begin{proposition}[Exact postcritical prefixes of projection critical values]
\label{prop:projection-critical-prefix}
Let $f$ be an irrational, analytically nonlinearizable Arnold map and
let $\pi$ be any coordinate projection of its canonical normalized
pair model. For $k\ge1$, put
\[
 V_k=f^k(\operatorname{Crit}(f)).
\]
The sets $V_k$ are pairwise disjoint, although the two points in a
single $V_k$ are allowed to coincide. There is an
$N_\pi\in\mathbb Z_{\ge0}\cup\{\infty\}$ such that
\[
 \operatorname{CV}(\pi)=\bigcup_{1\le k\le N_\pi}V_k.
\]
The union is empty for $N_\pi=0$ and means the whole actual forward
critical orbit for $N_\pi=\infty$. No closure is taken.
\end{proposition}
\begin{proof}
Write $\operatorname{Crit}(f)=\{c,\sigma(c)\}$, where
$\sigma(z)=1/\overline z$. Suppose two different generations meet.
Then, after relabeling and applying $\sigma$ if necessary, there are
$m>n\ge1$ with
\[
 f^m(c)=f^n(c)\quad\text{or}\quad
 f^m(c)=f^n(\sigma(c)).
\]
The first equality makes $c$ preperiodic. In the second case,
reflection gives $f^m(\sigma(c))=f^n(c)$, and consequently
\[
 f^{2m-n}(c)=f^m(\sigma(c))=f^n(c).
\]
Thus $c$ is again preperiodic. Reflection makes the other critical
point preperiodic as well, so $\mathcal P^+(f)$ is finite.
This contradicts the inclusion
$\mathbb S^1\subset\overline{\mathcal P^+(f)}$ in
Theorem~\ref{thm:Geyer-full-Julia}. Hence the generations are disjoint.

Both $A$ and $\pi$ are surjective maps of $\mathbb C^*$.
Indeed, their winding degree is one and they commute with $\sigma$.
Such a map is either a rotation or has essential singularities at
both ends, by the reflection and monomial argument above. In the
latter case the great Picard theorem, with zero omitted, gives every
nonzero value. Let $C=\operatorname{CV}(\pi)$. Surjectivity and the
local-degree chain rule give the exact set identities
\[
 \operatorname{CV}(\pi A)=C\cup\pi(\operatorname{CV}(A)),\qquad
 \operatorname{CV}(f\pi)=V_1\cup f(C).
\]
Since $\pi A=f\pi$, it follows that
\begin{equation}\label{eq:projection-prefix-recursion}
 C\cup\pi(\operatorname{CV}(A))=V_1\cup f(C),\qquad
 C\subset V_1\cup f(C).
\end{equation}
Corollary~\ref{cor:cyclic-simple-ramification} gives
$C\subset\bigcup_{k\ge1}V_k$.
The identity $\pi\sigma=\sigma\pi$ makes $C$ reflection-invariant.
Since each $V_k$ consists of a reflected pair or a single fixed point
of $\sigma$, each nonempty intersection $C\cap V_k$ equals $V_k$.

If $k\ge2$ and $V_k\subset C$, choose $v\in V_k$.
It is not in $V_1$, so \eqref{eq:projection-prefix-recursion} gives
$v=f(u)$ with $u\in C$. Write $u\in V_j$. Then
$v\in V_{j+1}\cap V_k$, and disjointness gives $j=k-1$.
Reflection invariance now gives $V_{k-1}\subset C$.
Thus the set of occupied generations is an initial segment of the
positive integers, which proves the asserted form of $C$.
\end{proof}

\begin{remark}
A finite postcritical prefix is not itself a global factorization
through an iterate of $f$. Such a factorization requires a compatible
lift through the branched covering, including the action of loops on
all sheets. The critical-value identity alone does not supply that
monodromy information or exclude asymptotic values of a projection.
\end{remark}

\subsection{Asymptotic values of the normalized dynamics}

\begin{lemma}[No accessible analytic completion at an essential end]
\label{lem:essential-end-maximality}
Let $\Phi=(\pi_1,\ldots,\pi_r):\mathbb C^*\to(\mathbb C^*)^r$ be
holomorphic. Suppose that $\Phi$ is a primitive parametrization of its
image germ at every point, and that distinct source points never
represent the same image-curve germ. Suppose also that at least one
coordinate $\pi_j$ has essential singularities at both $0$ and $\infty$.
There is no curve $\gamma:[0,1)\to\mathbb C^*$ escaping every compact
subset for which $\Phi(\gamma(t))$ tends to a point $w\in(\mathbb C^*)^r$
and whose tail lies in one irreducible analytic curve germ at $w$.
\end{lemma}
\begin{proof}
Assume that such a curve exists. Let $\psi:D\to(\mathbb C^*)^r$ be a
normalization of the indicated irreducible germ, with $D$ a sufficiently
small disk, $\psi(0)=w$, and $\psi$ injective. It is a primitive
parametrization even when its image has a singularity at $w$.

We attach $D$ to $X=\mathbb C^*$ by identifying $x\in X$ and $s\in D$
exactly when $\Phi(x)=\psi(s)$ and their image-curve germs agree.
Primitivity makes every such identification locally biholomorphic.
The assumed uniqueness of source points representing an image germ,
and the injectivity of $\psi$, make this a one-to-one identification
between open subsets of $X$ and $D$.

The graph of the identification is closed in $X\times D$.
Indeed, suppose matched points satisfy $x_n\to x$ and $s_n\to s$.
Then $\Phi(x)=\psi(s)$. If the two limiting irreducible image germs
were distinct, their intersection in a sufficiently small neighborhood
would be isolated. The common points $\Phi(x_n)=\psi(s_n)$ would
therefore eventually equal $\Phi(x)$. Local injectivity of the two
primitive parametrizations then gives $x_n=x$ and $s_n=s$, which
already identifies the limiting germs. This contradiction shows that
the limit is matched. Hence the open gluing produces a Hausdorff,
second-countable Riemann surface $Y$ containing $X$ and $D$ as open
subsurfaces. The maps $\Phi$ and $\psi$ glue to a holomorphic map
$\widehat\Phi:Y\to(\mathbb C^*)^r$.

The tail of $\gamma$ represents the same curve germ as $\psi$.
Indeed, the inverse image of the chosen analytic curve under $\Phi$
is locally either discrete or open. A nonconstant continuous tail
cannot lie in its discrete part. The local defining equations
therefore vanish identically near the moving points of the tail,
and continuity handles any constant subarcs. Its normalized parameter
tends to zero. If $0\in D$ were identified with a point of $X$, the gluing
coordinate would make $\gamma$ converge to that point in $X$,
contrary to escape. Thus $Y$ is a proper extension of $X$.

The inclusion $\mathbb C^*\hookrightarrow Y$ rules out hyperbolicity:
its composition with the universal covering $\mathbb C\to\mathbb C^*$
would lift to a nonconstant entire map into the disk. Compact
uniformization types are ruled out by the nonconstant holomorphic
coordinate $\widehat\pi_j:Y\to\mathbb C^*$. Consequently $Y$ is
conformally either $\mathbb C$ or $\mathbb C^*$.
An injective holomorphic map $\mathbb C^*\to\mathbb C^*$ is an
automorphism. Indeed, Picard excludes essential singularities at its
ends, and the resulting nonvanishing rational function has the form
$cz^d$, with $d=\pm1$ by injectivity. Hence $Y\not\cong\mathbb C^*$.
An injective holomorphic map $\mathbb C^*\to\mathbb C$ likewise
extends rationally across both ends and has degree one. It is
$az+b$ or $a/z+b$, with $a\ne0$. Thus the extension $X\subset Y$
fills one of the two punctures. The holomorphic map $\widehat\pi_j$
then removes that end singularity of $\pi_j$, contrary to the
assumed essential singularities.
\end{proof}

\begin{proposition}[No asymptotic values of the normalized dynamics]
\label{prop:normalized-no-asymptotic}
In the canonical normalized pair model of
Proposition~\ref{prop:commuting-graph-parabolic}, the global
map $A:\mathbb C^*\to\mathbb C^*$ has no asymptotic value in
$\mathbb C^*$.
\end{proposition}
\begin{proof}
First, the Arnold map $f$ has no asymptotic value in $\mathbb C^*$.
Indeed, an asymptotic curve $w(t)$ to an end lifts through
$w=e^{2\pi iz}$ to a curve $z(t)$ with $|z(t)|\to\infty$.
If $f(w(t))\to v\in\mathbb C^*$, choose a logarithm near $v$.
The identity $e^{2\pi iF(z(t))}=f(w(t))$ then makes $F(z(t))$
converge to a finite lift of $v$, contrary to
Lemma~\ref{lem:no-asymptotic}.

We record a consequence used below. If $\eta(t)$ is any continuous
curve in $\mathbb C^*$ and $f(\eta(t))\to v\in\mathbb C^*$,
then $\eta(t)$ converges to one point of $f^{-1}(v)$.
Otherwise, if $\eta$ has no cluster point in $\mathbb C^*$, it
escapes every compact set and supplies an asymptotic value of $f$.
If it has a cluster point $w\in\mathbb C^*$, then $f(w)=v$.
Choose a small closed disk $\overline D$ about $w$, contained in
$\mathbb C^*$, with
\[
 f^{-1}(v)\cap\overline D=\{w\},\qquad
 \epsilon=\min_{\partial D}|f-v|>0.
\]
A sufficiently late tail satisfies $|f(\eta(t))-v|<\epsilon$.
Once it enters $D$, it cannot leave. Its only possible cluster
point there is $w$, so $\eta(t)\to w$.

Let $\Phi=(\pi_0,\pi_1)$ denote the canonical pair and put $r=2$.
Besides local primitivity, this normalization has the global
branch-uniqueness property required in
Lemma~\ref{lem:essential-end-maximality}: its points are precisely
the image-curve germs in
Lemma~\ref{lem:canonical-image-germ-surface}. Thus two points
representing the same image germ are equal. The statement uses
neither a proper projection nor ambient local finiteness of the
whole saturated image.

By reflection symmetry and winding degree one, each projection
is either a rotation or has essential singularities at both ends.
If $\pi_j(z)=cz$ for some $j$, the identity $\pi_j A=f\pi_j$
makes $A$ a rotation conjugate of $f$, and the assertion follows.
We may therefore suppose that the projections have essential
singularities at both ends.

Assume for a contradiction that a curve $\gamma(t)$ escapes every
compact subset of $X=\mathbb C^*$ while $A(\gamma(t))\to a\in X$.
For every $j$,
\[
 f(\pi_j(\gamma(t)))=\pi_j(A(\gamma(t)))\longrightarrow\pi_j(a).
\]
The preceding convergence argument gives points $w_j\in\mathbb C^*$
with
\[
 \pi_j(\gamma(t))\longrightarrow w_j,\qquad
 f(w_j)=\pi_j(a).
\]
Put $w=(w_0,\ldots,w_{r-1})$.
Let $C_a$ be the irreducible image-curve germ of $\Phi$ at $a$.
Choose a coordinate disk $U_a$ about $a$ on which $\Phi$ is injective
and whose image lies in a fixed representative of $C_a$.
The product map
\[
 \mathcal F(z_0,\ldots,z_{r-1})=(f(z_0),\ldots,f(z_{r-1}))
\]
is a finite holomorphic map locally at $w$, since each one-variable
factor is nonconstant. Therefore $\mathcal F^{-1}(C_a)$ has
finitely many irreducible one-dimensional germs at $w$.
The identity $\mathcal F\Phi=\Phi A$ puts the tail of
$\Phi\gamma$ in their union.

After shrinking the neighborhood of $w$, distinct branches meet
only at $w$. The tail also avoids $w$. Indeed, whenever a late
point $x=\gamma(t)$ satisfies $\Phi(x)=w$, we have
$\Phi(Ax)=\Phi(a)$. Shrink the coordinate disk at $a$ so that
$\Phi$ is injective there. Since $Ax$ is in that disk, $Ax=a$.
Choose a coordinate neighborhood $U_x$ of $x$ with $A(U_x)\subset U_a$.
The local identity on $U_x$ then puts the image germ of $\Phi$ at $x$
in one of these finitely many branches. Global branch uniqueness gives at most one such $x$
per branch. Escape of $\gamma$ excludes this finite set on a
sufficiently late tail. Continuity now puts that entire tail in
one irreducible branch. This is precisely the accessible analytic
completion forbidden by Lemma~\ref{lem:essential-end-maximality}.
The contradiction proves the proposition.
\end{proof}

\begin{remark}
The proposition concerns the dynamics $A$, not the projections.
It neither proves that a projection is proper nor excludes its
own asymptotic values. In particular, absence of asymptotic values
of $A$ does not make the correspondence single-valued on the
original punctured plane.
\end{remark}

\subsection{Analytic linearization under postcritical separation}

\begin{lemma}[Postcritical separation forces analytic linearization]
\label{lem:postcritical-separation-linearization}
Let $G:\mathbb C^*\to\mathbb C^*$ be holomorphic, with no asymptotic
value in $\mathbb C^*$. Suppose that $G|_{\mathbb S^1}$ is an
orientation-preserving analytic circle diffeomorphism with irrational
rotation number. Put
\[
 \mathcal P^+(G)=\bigcup_{n\ge1}G^n(\operatorname{Crit}(G)),
\]
where closure below is taken in $\mathbb C^*$.
If
\[
 \mathbb S^1\cap\overline{\mathcal P^+(G)}=\varnothing,
\]
then $G|_{\mathbb S^1}$ is analytically conjugate to a rotation.
Consequently, if it is not analytically linearizable, then
\[
 \mathbb S^1\subset\overline{\mathcal P^+(G)}.
\]
\end{lemma}
\begin{proof}
First observe that every iterate $G^n$ has no asymptotic value in
$\mathbb C^*$. Indeed, for any continuous curve $\eta(t)$ such that
$G(\eta(t))\to v\in\mathbb C^*$, either $\eta$ escapes every compact
set, contradicting the hypothesis, or it has a finite cluster point
$w\in G^{-1}(v)$. In the second case choose a small closed disk
$\overline D\Subset\mathbb C^*$ with
\[
 G^{-1}(v)\cap\overline D=\{w\},\qquad
 \min_{\partial D}|G-v|>0.
\]
The image of a sufficiently late tail stays closer to $v$ than this
boundary minimum. Once the tail enters $D$, it cannot leave, so
$\eta(t)\to w$. Repeating this argument shows that
$G^n(\gamma(t))\to v\in\mathbb C^*$ forces $\gamma(t)$ to converge
in $\mathbb C^*$, which rules out an asymptotic curve for $G^n$.

Choose $\delta>0$ such that the annulus
\[
 U=\{e^{-2\pi\delta}<|z|<e^{2\pi\delta}\}
\]
is disjoint from $\overline{\mathcal P^+(G)}$.
The local-degree chain rule gives
\[
 \operatorname{CV}(G^n)\subset\mathcal P^+(G).
\]
Thus $G^n:(G^n)^{-1}(U)\to U$ is a covering. To justify continuation
directly, an inverse lift along a path in $U$ can fail at a finite
endpoint only by escaping every compact set, which would give an
asymptotic value of $G^n$, or by converging to a critical point over
that endpoint, which is excluded by the choice of $U$. The finite
cluster-point trapping argument above establishes convergence whenever
a finite cluster point occurs. Every connected component of the
preimage therefore covers $U$.

Let $U_n$ be the component containing $\mathbb S^1$. The restriction
$G^n|_{\mathbb S^1}$ is a diffeomorphism of degree one. In particular,
the generator of $\pi_1(U)$ has a closed inverse lift in
$\mathbb S^1\subset U_n$. The subgroup corresponding to the connected
covering $G^n:U_n\to U$ contains this generator, so the covering has
degree one. Its inverse
\[
 g_n:U\longrightarrow U_n\subset\mathbb C^*,\qquad n\ge0,
\]
is holomorphic and univalent, with $g_0=\mathrm{id}$ and
$g_n|_{\mathbb S^1}=(G|_{\mathbb S^1})^{-n}$.

Write $E(z)=e^{2\pi iz}$ and
$S_\delta=\{z:|\operatorname{Im}z|<\delta\}$.
Choose the lift $H_n:S_\delta\to\mathbb C$ of $g_nE$ such that
\[
 EH_n=g_nE,\qquad 0\le H_n(0)<1.
\]
Then
\[
 H_n(z+1)=H_n(z)+1,\qquad
 H_n(\mathbb R)=\mathbb R,\qquad H_n'(x)>0\quad(x\in\mathbb R).
\]
The lift is univalent. In fact, $H_n(z_1)=H_n(z_2)$ first gives
$g_n(Ez_1)=g_n(Ez_2)$, hence $z_1-z_2\in\mathbb Z$ by univalence
of $g_n$, and the degree-one translation identity then gives
$z_1=z_2$.

Here are uniform bounds that exclude degeneration of these inverse
iterates. The conformal map
\[
 \psi(\zeta)=\frac{2\delta}{\pi}
 \log\frac{1+\zeta}{1-\zeta}
\]
maps the unit disk onto $S_\delta$, with $\psi(0)=0$ and
$\psi'(0)=4\delta/\pi$. Apply the univalent distortion theorem to
\[
 K_n(\zeta)=
 \frac{H_n(\psi(\zeta))-H_n(0)}{H_n'(0)\psi'(0)}.
\]
For $0\le x\le1$, put
$s=\psi^{-1}(x)=\tanh(\pi x/(4\delta))$. Since
$\psi'(s)=\psi'(0)/(1-s^2)$, the distortion inequalities give
\[
 \left(\frac{1-s}{1+s}\right)^2
 \le\frac{H_n'(x)}{H_n'(0)}
 \le\left(\frac{1+s}{1-s}\right)^2.
\]
Set $M=e^{\pi/\delta}$. Then
\[
 M^{-1}\le\frac{H_n'(x)}{H_n'(0)}\le M\quad(0\le x\le1),
 \qquad \int_0^1H_n'(x)\,dx=1.
\]
It follows that
\begin{equation}\label{eq:uniform-inverse-density-bounds}
 M^{-1}\le H_n'(0)\le M,\qquad
 M^{-2}\le H_n'(x)\le M^2\quad(x\in\mathbb R).
\end{equation}
The growth bound for normalized univalent functions on the disk,
together with $0\le H_n(0)<1$ and the bound on $H_n'(0)$, gives
uniform bounds for $H_n$ on every compact subset of $S_\delta$.
The same holds for $H_n'$ by Cauchy's estimates. Periodicity makes
these bounds uniform on every closed smaller strip modulo real
translations by integers.

Define the holomorphic periodic densities
\[
 \rho_N(z)=\frac1N\sum_{n=0}^{N-1}H_n'(z).
\]
A subsequence converges locally uniformly on $S_\delta$ to a
holomorphic periodic function $\rho$. By
\eqref{eq:uniform-inverse-density-bounds},
\[
 \rho(x)\ge M^{-2}>0\quad(x\in\mathbb R),\qquad
 \int_0^1\rho(x)\,dx=1.
\]
Let $\widetilde G$ be any increasing real lift of the circle map
$G|_{\mathbb S^1}$. For $n\ge1$, the real maps
$H_n\circ\widetilde G$ and $H_{n-1}$ differ by an integer, so
\[
 H_n'(\widetilde G(x))\widetilde G'(x)=H_{n-1}'(x).
\]
Consequently
\[
 \rho_N(\widetilde G(x))\widetilde G'(x)-\rho_N(x)
 =\frac{\widetilde G'(x)-H_{N-1}'(x)}{N}.
\]
The right-hand side tends uniformly to zero on $\mathbb R$, since
both derivatives are bounded and periodic. Passing to the chosen
subsequence gives
\[
 \rho(\widetilde G(x))\widetilde G'(x)=\rho(x).
\]
The primitive $L(z)=\int_0^z\rho(w)\,dw$ on the simply connected
strip satisfies
\[
 L(z+1)=L(z)+1,\qquad L'(x)>0,
 \qquad L(\widetilde G(x))-L(x)=\theta
\]
for a constant $\theta$. Thus $L$ induces an analytic circle
diffeomorphism conjugating $G$ to the rotation by $\theta$, whose
rotation number is that of $G$.

Finally, if $G$ is not analytically linearizable, the proved
implication gives at least one point in
$\mathbb S^1\cap\overline{\mathcal P^+(G)}$.
The latter closed set is forward invariant under $G$, and the
irrational analytic circle diffeomorphism is minimal by Denjoy's
theorem. The forward orbit of that point is dense in the circle,
which proves the asserted inclusion of all of $\mathbb S^1$.
\end{proof}

\subsection{Bounded critical depths and finite prefixes}
\begin{proposition}[Uniform avoidance for bounded critical depths]
\label{prop:normalized-critical-orbit-avoidance}
Let $f$ be an irrational analytically nonlinearizable Arnold map.
Consider its canonical pair model for a commutant
$h\notin\langle f\rangle$. Write
$\Phi=(\pi_0,\pi_1)$ and $r=2$.
For every $x\in\operatorname{Crit}(A)$ there are uniquely determined
nonnegative depths $d_j(x)$ and possibly nonunique choices
$c_j(x)\in\operatorname{Crit}(f)$ such that
\[
 \pi_j(x)=f^{d_j(x)}(c_j(x)),\qquad \min_jd_j(x)=0.
\]
Only the depths are asserted to be unique.
For $D\in\mathbb Z_{\ge0}$ put
\[
 C_D=\{x\in\operatorname{Crit}(A):\max_jd_j(x)\le D\}.
\]
Then, with closure taken in $\mathbb C^*$,
\begin{equation}\label{eq:bounded-depth-orbits-avoid-circle}
 \overline{\bigcup_{x\in C_D}\{A^n(x):n\ge0\}}
 \cap\mathbb S^1=\varnothing.
\end{equation}
In particular, every individual critical orbit has closure disjoint
from $\mathbb S^1$.
\end{proposition}
\begin{proof}
At $x\in\operatorname{Crit}(A)$ the local-degree identity is
\[
 2e_{\pi_j}(Ax)=e_f(\pi_jx)e_{\pi_j}(x).
\]
If $\pi_jx\in\operatorname{Crit}(f)$, then
$e_{\pi_j}(x)=1$, since every projection is unramified over
$\operatorname{Crit}(f)$. Otherwise $e_f(\pi_jx)=1$, and the bound
$e_{\pi_j}(x)\le2$ forces $e_{\pi_j}(x)=2$. In the latter case,
$\pi_jx$ is a critical value of $\pi_j$ and belongs to
$\mathcal P^+(f)$. The primitive-tuple ramification lemma ensures
that the first case occurs for at least one coordinate. This gives
the displayed depth representation with minimum depth zero.
The absence of critical relations and the separation of distinct
positive postcritical levels make the depths unique, although the
two critical choices can coincide after the same number of iterates.

Suppose \eqref{eq:bounded-depth-orbits-avoid-circle} fails. There are
$x_\nu\in C_D$, integers $n_\nu\ge0$, and $z\in\mathbb S^1$ such that
\[
 y_\nu=A^{n_\nu}(x_\nu)\longrightarrow z.
\]
The depth vectors and critical-point choices range over a finite
set. After passing to a subsequence, write
\[
 d_j(x_\nu)=d_j,\qquad c_j(x_\nu)=c_j
 \qquad(0\le j<r).
\]
Choose $k$ with $d_k=0$ and put $t=\pi_k(z)\in\mathbb S^1$.
Semiconjugacy gives
\[
 f^{n_\nu}(c_k)=\pi_k(y_\nu)\longrightarrow t.
\]
The two critical points of $f$ are exchanged by
$\sigma(w)=1/\overline w$, and $f\sigma=\sigma f$.
Thus every $c_j$ is either $c_k$ or $\sigma(c_k)$. Since
$\sigma(t)=t$, continuity implies
\[
 f^{n_\nu}(c_j)\longrightarrow t,
 \qquad
 \pi_j(z)=\lim_{\nu\to\infty}f^{d_j+n_\nu}(c_j)=f^{d_j}(t).
\]
Here the depths $d_j$ are fixed. Neither the initial points $x_\nu$
nor the times $n_\nu$ need be fixed, and no assumption
$n_\nu\to\infty$ is used.

In the pair model, $\pi_1=h\pi_0$ on the circle. If $k=0$, this
gives $h(t)=f^{d_1}(t)$. If $k=1$, it gives
$h^{-1}(t)=f^{d_0}(t)$. Two circle commutants of $f$ that agree
at one point agree on its dense $f$-orbit and hence everywhere.
Either equality therefore implies $h\in\langle f\rangle$, contrary
to the hypothesis.

This proves \eqref{eq:bounded-depth-orbits-avoid-circle}.
Every fixed critical point has a finite depth vector and belongs
to some $C_D$, which proves the final assertion.
\end{proof}

\begin{corollary}[Infinitely many critical values of an extra model]
\label{cor:normalized-infinite-critical-values}
Under the hypotheses of
Proposition~\ref{prop:normalized-critical-orbit-avoidance}, the map
$A$ has infinitely many distinct critical values in $\mathbb C^*$.
In particular, $\operatorname{Crit}(A)\ne\varnothing$.
\end{corollary}
\begin{proof}
Suppose $\operatorname{CV}(A)$ is finite. For every one of these
values $v$ choose a critical point $x_v$ with $A(x_v)=v$.
The preceding proposition gives
\[
 \overline{\{A^n(v):n\ge0\}}\cap\mathbb S^1=\varnothing.
\]
Since there are only finitely many such $v$, it follows that
\[
 \overline{\mathcal P^+(A)}\cap\mathbb S^1=\varnothing,
 \qquad
 \mathcal P^+(A)=\bigcup_{n\ge0}A^n(\operatorname{CV}(A)).
\]
The map $A$ has no asymptotic value in $\mathbb C^*$ by
Proposition~\ref{prop:normalized-no-asymptotic}.
Lemma~\ref{lem:postcritical-separation-linearization} therefore
analytically linearizes $A|_{\mathbb S^1}$. Its analytic circle
conjugacy with $f$ would linearize $f$, contrary to the hypothesis.
\end{proof}

\begin{theorem}[Finite postcritical prefixes force an iterate]
\label{thm:bounded-critical-depth-rigidity}
Let $f$ be an irrational analytically nonlinearizable Arnold map.
If both projections of the canonical pair model of an analytic
commutant $h$ have finitely many critical values, then
$h\in\langle f\rangle$. Equivalently, every extra commutant has
at least one canonical projection with
\[
 \operatorname{CV}(\pi_j)=\mathcal P^+(f).
\]
No hypothesis on projection asymptotic values is imposed.
\end{theorem}
\begin{proof}
Suppose that $h\notin\langle f\rangle$ and that both projection
prefixes are finite. Proposition~\ref{prop:projection-critical-prefix} gives
integers $N_j\ge0$ such that
\[
 \operatorname{CV}(\pi_j)=\bigcup_{k=1}^{N_j}
 f^k(\operatorname{Crit}(f)).
\]
At each $x\in\operatorname{Crit}(A)$, the preceding proposition's
local-degree argument shows that either $d_j(x)=0$, or $\pi_jx$ is
a critical value of $\pi_j$. Consequently
\[
 d_j(x)\le N_j,\qquad
 \operatorname{Crit}(A)=C_D,\qquad D=\max_jN_j.
\]
Applying \eqref{eq:bounded-depth-orbits-avoid-circle} now gives
\[
 \overline{\mathcal P^+(A)}\cap\mathbb S^1=\varnothing.
\]
The normalized dynamics $A$ has no asymptotic value in $\mathbb C^*$
by Proposition~\ref{prop:normalized-no-asymptotic}. Therefore
Lemma~\ref{lem:postcritical-separation-linearization} analytically
linearizes $A|_{\mathbb S^1}$. Its analytic circle conjugacy with
$f$ then linearizes $f$, contradicting the hypothesis.

The contradiction proves the implication. By
Proposition~\ref{prop:projection-critical-prefix}, every infinite
prefix is precisely $\mathcal P^+(f)$, giving the equivalent assertion.
\end{proof}

\section{Factorization and irrational rigidity}
\label{sec:factorization}
To apply the finite-prefix criterion, we bound the critical fibers of the
source map and pass to entire circle lifts. A common right factor then
removes an iterate from a projection while preserving the source map.
The postcritical depth of one source critical point bounds how long
this process can continue.

\subsection{Critical fibers and the greatest common right factor}

\begin{lemma}[Uniformly finite critical fibers of the canonical dynamics]
\label{lem:canonical-finite-critical-fibers}
Let $f$ be an irrational analytically nonlinearizable Arnold map.
Let $\Phi=(\pi_0,\ldots,\pi_{r-1}):X\to(\mathbb C^*)^r$ be the
canonical normalized tuple, with global image-germ uniqueness. Assume
$f\pi_j=\pi_jA$, the conclusions of
Corollary~\ref{cor:cyclic-simple-ramification}, and pairwise disjointness
of the sets
\[
 P_n=f^n(\operatorname{Crit}f),\qquad n\ge0.
\]
In the Arnold model the disjointness includes the zeroth generation,
by Corollary~\ref{cor:cyclic-simple-ramification} and
Proposition~\ref{prop:projection-critical-prefix}.
Then, for every $y\in X$,
\[
 \#\{x\in X:A(x)=y,\ A'(x)=0\}\le4^r.
\]
Here derivatives can equivalently be replaced by local degrees.
For the canonical pair used here, $r=2$ and the bound is $16$.
\end{lemma}
\begin{proof}
Fix $x\in\operatorname{Crit}A$ with $A(x)=y$.
The local-degree identity is
\[
 2e_{\pi_j}(y)=e_f(\pi_j(x))e_{\pi_j}(x).
\]
If $\pi_j(x)\in\operatorname{Crit}f$, then $e_f(\pi_j(x))=2$
and $e_{\pi_j}(x)=1$, because $\pi_j$ is unramified over
$\operatorname{Crit}f$. Otherwise the right side is at most two.
Thus $e_{\pi_j}(y)=1$ for every $j$. Moreover,
\[
 \pi_j(x)\notin\operatorname{Crit}f
 \quad\Longrightarrow\quad
 e_{\pi_j}(x)=2
 \quad\Longrightarrow\quad
 \pi_j(x)\in\operatorname{CV}(\pi_j)\subset\bigcup_{n\ge1}P_n.
\]
Consequently, for every $j$, there is a uniquely determined integer
$d_j\ge0$ such that
\[
 \pi_j(x)\in P_{d_j},\qquad
 \pi_j(y)=f(\pi_j(x))\in P_{d_j+1}.
\]
Disjointness of the generations makes $d_j$ depend only on $y$,
not on the chosen critical preimage $x$. Since $\#P_n\le2$,
\[
 \Phi(x)\in E_y:=\prod_{j=0}^{r-1}P_{d_j(y)},
 \qquad \#E_y\le2^r.
\]

Let $C_y$ be the image-curve germ of $\Phi$ at $y$.
Every coordinate projection is regular at $y$, so this is an embedded
analytic curve germ with a local parametrization
$t\mapsto(v_0(t),\ldots,v_{r-1}(t))$ for which every $v'_j(0)\ne0$.
Fix a tuple $v\in E_y$ which actually occurs as $\Phi(x)$, and put
$\mathcal F=(f,\ldots,f)$. At $v$ this is a finite holomorphic map
of local degree
\[
 D_v=\prod_j e_f(v_j)\le2^r.
\]
Its inverse image of $C_y$ has at most $D_v$ irreducible curve germs
at $v$. This finiteness does not require the full saturated image to
be locally finite. Explicitly, in local source and target coordinates
the equations are $u_j^{\epsilon_j}=w_j(t)$ with
$\epsilon_j\in\{1,2\}$, $w_j(0)=0$, and $w'_j(0)\ne0$.
For each critical coordinate write $w_j(t)=t\eta_j(t)$ and choose
a holomorphic square root of the nonzero unit $\eta_j$.
The substitution $t=s^2$ produces only finitely many sign choices,
at most $\prod_j\epsilon_j$. If every $\epsilon_j=1$, the inverse
curve germ is unique.

For each critical preimage $x$ with $\Phi(x)=v$, the identity
$\mathcal F\Phi=\Phi A$ implies that the image-curve germ of
$\Phi$ at $x$ is one of these inverse curve germs. Indeed, $A$ is
nonconstant and open locally, so this germ maps onto $C_y$.
Global image-germ uniqueness of the canonical normalization says
that two different source points cannot represent the same germ.
Therefore at most $D_v\le2^r$ such points lie over this tuple $v$.
Summing over the at most $2^r$ possible tuples proves the bound.
\end{proof}

\begin{lemma}[A greatest common factor in the class of entire circle lifts]
\label{lem:real-entire-greatest-factor}
Let $U,V:\mathbb C\to\mathbb C$ be entire functions satisfying
\[
 U(z+1)=U(z)+1,\qquad V(z+1)=V(z)+1,
 \qquad U(\overline z)=\overline{U(z)},\quad
 V(\overline z)=\overline{V(z)},
\]
and suppose $U'(x),V'(x)>0$ for every $x\in\mathbb R$.
There are entire functions $H,U_1,V_1$ such that
\[
 U=U_1\circ H,\qquad V=V_1\circ H,
\]
and each of $H,U_1,V_1$ is real, commutes with translation by one,
and has positive derivative on $\mathbb R$.  The map $H$ is
surjective and can be chosen to be a strong greatest generalized
common right factor of $U,V$.  In particular, if $U,V$ have a
transcendental entire generalized common right factor, then $H$ is
transcendental.
\end{lemma}

\begin{proof}
We use the analytic equivalence relation in the proof of
Eremenko--Rubel's greatest-common-right-factor theorem
\cite[Theorem~1.1 and Section~2]{EremenkoRubel1996}.
Let
\[
 E=\{(z,w)\in\mathbb C^2: U(z)=U(w),\ V(z)=V(w)\},
\]
and let $E^*$ be its perfect part, obtained by deleting its isolated
points.  The cited construction proves that $E^*$ is an analytic
equivalence relation of pure dimension one, with no vertical or
horizontal component, and gives a surjective holomorphic quotient
\[
 h:\mathbb C\longrightarrow S
\]
whose fibers are exactly the equivalence classes of $E^*$.
Here the quotient surface is taken to be the image $S=h(\mathbb C)$.
The quotient $S$ is a Riemann surface and there are nonconstant
holomorphic functions $u,v:S\to\mathbb C$ such that
$U=u\circ h$ and $V=v\circ h$.  The same construction gives the
strong greatest-factor property.  More explicitly, the graph of
the fiber relation of any generalized common right factor is a
purely one-dimensional analytic subset of $E$, so it is contained
in $E^*$.

For clarity, the quotient here is the quotient of the analytic
equivalence relation, rather than the set-theoretic image of
$(U,V)$ with an assumed analytic-space structure.  This avoids
any assumption that the latter image is closed or locally finite.
By uniformization and Liouville's theorem, a nonconstant
holomorphic image of $\mathbb C$ is parabolic.  The nonconstant
functions $u,v$ rule out the compact possibilities, so $S$ is
conformally $\mathbb C$ or $\mathbb C^*$.

The map $(z,w)\mapsto(z+1,w+1)$ preserves $E$ and $E^*$, in both
directions.  Thus
\[
 \tau(h(z))=h(z+1)
\]
is a well-defined bijection of $S$.  It is holomorphic, including
at branch values of $h$.  Indeed, near any chosen preimage, choose
local coordinates in which $h$ is $t\mapsto t^m$.  The local
holomorphic function $h(z+1)$ is constant on these local fibers,
so its power series contains only powers divisible by $m$ and
descends holomorphically.  The same argument for translation by
$-1$ proves that $\tau$ is an automorphism.  This construction also
gives the global identities
\[
 u\circ\tau=u+1,\qquad v\circ\tau=v+1.
\]
In particular, the descent uses the globally specified fiber
relation, so no single-valued continuation along unverified paths
is being assumed.

Suppose $S=\mathbb C^*$.  Its automorphism $\tau$ is either
$s\mapsto cs$ or $s\mapsto c/s$, where $c\ne0$.
The second possibility has order two and would imply $v=v+2$.
In the first case, the Laurent series of $v$ on $\mathbb C^*$
shows that the constant Laurent coefficient of $v(cs)-v(s)$ is
zero, whereas the identity $v(cs)-v(s)=1$ gives coefficient one.
Both possibilities are impossible.  Hence $S=\mathbb C$.
Every automorphism of $\mathbb C$ is affine.  The identity
$v\circ\tau=v+1$ rules out a fixed point of $\tau$, so a conformal
coordinate on $S$ can be chosen with
\[
 \tau(s)=s+1.
\]

Complex conjugation preserves $E^*$ and therefore descends, by
the same local argument, to an antiholomorphic involution $\iota$
of $S$ satisfying
\[
 h(\overline z)=\iota(h(z)),\qquad
 u(\iota(s))=\overline{u(s)},\qquad
 v(\iota(s))=\overline{v(s)}.
\]
It commutes with $\tau$, because conjugation commutes with
translation by one on the source.  An antiholomorphic automorphism
of $\mathbb C$ has the form $s\mapsto a\overline s+d$.
Commutation with $s\mapsto s+1$ forces $a=1$, and the involution
identity forces $d+\overline d=0$.  Replacing the factor coordinate
$s$ by $s-d/2$ preserves $\tau(s)=s+1$ and makes $\iota$ ordinary
conjugation.  Write the resulting quotient and outer functions as
$H,U_1,V_1$.  They are real entire functions, and the equivariance
identities give translation degree one for all three.

On the real axis,
\[
 V'(x)=V_1'(H(x))H'(x)>0.
\]
Both factors on the right are real, so neither vanishes.
Consequently $H'$ has a constant sign on $\mathbb R$.
Since $H(x+1)-H(x)=1$, that sign is positive.  Moreover,
$H(x)-x$ is periodic on $\mathbb R$, so $H(\mathbb R)=\mathbb R$.
The displayed derivative identity now proves $V_1'>0$ everywhere
on $\mathbb R$, and $U'=U_1'(H)H'$ similarly proves $U_1'>0$.
Thus all three functions descend to orientation-preserving real
analytic circle diffeomorphisms.  Surjectivity on $\mathbb C$
also follows directly from Picard's theorem: if $H$ omitted a
value, its translation identity would make it omit every integer
translate of that value.

Finally, if a transcendental entire function $h_0$ is a generalized
common right factor, the greatest-factor property gives
$H=\gamma\circ h_0$, with $\gamma$ holomorphic on $h_0(\mathbb C)$.
A transcendental entire function has infinite fibers at all but
at most one value.  The corresponding fibers of $H$ are therefore
infinite, so $H$ cannot be a polynomial.
\end{proof}

\subsection{Circle lifts and the affine left factor}
\begin{lemma}[The entire lift of the canonical dynamics]
\label{lem:canonical-lift-critical-fibers}
Let $A$ be the dynamics of a canonical extra pair
for an irrational analytically nonlinearizable
Arnold map, and let $r$ be the number of coordinate projections.
Its entire lift $\widetilde A$ is transcendental, has no finite
asymptotic value, and satisfies
\[
 \#\{z:\widetilde A(z)=v,\ \widetilde A'(z)=0\}\le4^r
 \qquad(v\in\mathbb C).
\]
It can be normalized once and for all by
$\tau(\widetilde A)=\tau(F)$, where $F$ is the fixed Arnold lift
and $\tau$ denotes the real translation number.  For this
normalization, every entire degree-one real lift $\Pi$ of an
analytic circle projection $\pi$ satisfying $\pi A=f\pi$ obeys
the exact identity
\[
 \Pi\widetilde A=F\Pi.
\]
\end{lemma}
\begin{proof}
The winding degree of $A$ is one, so its entire lift satisfies
$\widetilde A(z+1)=\widetilde A(z)+1$.  It is real and has positive
derivative on the real axis.  If it were a polynomial, its
translation identity would make it $z+c$ with $c\in\mathbb R$.
The circle projection would then analytically conjugate $f$ to a
rotation, contrary to the hypothesis.  Thus the lift is
transcendental.

By Lemma~\ref{lem:canonical-finite-critical-fibers}, every critical
fiber of $A$ has at most $4^r$ points.  Critical points of
$\widetilde A$ project exactly to critical points of $A$ under
$z\mapsto e^{2\pi iz}$.  Among the integer translates of any
one lift of a base point, at most one maps to a specified $v$,
because $\widetilde A(z+n)=\widetilde A(z)+n$.  This proves the
same bound for each critical fiber of $\widetilde A$.

Proposition~\ref{prop:normalized-no-asymptotic} excludes asymptotic
values of $A$ in $\mathbb C^*$.  Suppose that a curve $\gamma$
escaping every compact subset of $\mathbb C$ satisfied
$\widetilde A(\gamma(t))\to v\in\mathbb C$.  Put
\[
 \xi(t)=e^{2\pi i\gamma(t)},\qquad b=e^{2\pi iv}.
\]
Then $A(\xi(t))\to b$.  If $\xi$ had an accumulation point
$w\in\mathbb C^*$, continuity would give $A(w)=b$.  Choose a
small disk about $w$, with closure in $\mathbb C^*$, containing
no other preimage of $b$ and whose boundary avoids $A^{-1}(b)$.
For sufficiently late times, $A(\xi(t))$ is separated from the
image of that boundary.  Once $\xi$ enters the disk it cannot
leave, and it therefore converges to $w$.  A logarithm on this
disk implies that $\gamma$ converges to one finite lift of $w$,
a contradiction.  Thus $\xi$ escapes every compact subset of
$\mathbb C^*$ and gives the excluded asymptotic value $b$ of $A$.

The circle maps $A$ and $f$ are conjugate by a degree-one
orientation-preserving projection.  Their lift translation
numbers therefore differ by an integer, and changing the lift
of $A$ by that integer gives the stated normalization.
For any lift $\Pi$ of a semiconjugating circle projection, the
two entire lifts of $\pi A=f\pi$ differ by an integer:
\[
 \Pi\widetilde A=F\Pi+k.
\]
On the real axis this says that
$\Pi\widetilde A\Pi^{-1}=F+k$.  Translation number is invariant
under conjugacy by a degree-one increasing real lift, and
$\tau(F+k)=\tau(F)+k$.  The fixed normalization thus forces
$k=0$, independently of the choice of $\Pi$.
\end{proof}

\Needspace{3\baselineskip}
\begin{lemma}[An affine left factor]
\label{lem:affine-left-factor}
Let $B,L,H$ be entire degree-one real lifts of
orientation-preserving analytic circle diffeomorphisms, and
suppose
\[
 B=L\circ H.
\]
Assume that $H$ is transcendental, that every critical fiber of
$B$ is finite, and that $B$ has no finite asymptotic value.
Then $L(z)=z+c$ for some $c\in\mathbb R$.
\end{lemma}
\begin{proof}
Every fiber of $H$ is infinite.  Otherwise translation by an
integer would produce infinitely many values with finite fibers,
whereas a transcendental entire function has at most one such
finite value by the great Picard theorem.  In particular, $H$
is surjective.  If $L'(s)=0$, then every point of $H^{-1}(s)$
would be a critical point of $B$ in the single fiber over $L(s)$.
This contradicts the finite-critical-fiber hypothesis.  Therefore
$L'$ has no zero.

We next prove that neither entire factor has a finite asymptotic
value.  A curve along which $H$ tends to $s\in\mathbb C$ would
make $B$ tend to $L(s)$, so $H$ has no finite asymptotic value.
Suppose that $L$ had an asymptotic curve to $v\in\mathbb C$.
We may choose such a curve $\eta:[0,\infty)\to\mathbb C$
avoiding the countable set $\operatorname{CV}(H)$.  To justify
this choice, for each $n$ choose the component $U_n$ containing
a sufficiently late tail of the original curve in the open set
\[
 \{s:|s|>n,\ |L(s)-v|<1/n\}.
\]
These components are nested.  Choose $p_n\in
U_n\setminus\operatorname{CV}(H)$ and join $p_n$ to $p_{n+1}$
inside $U_n\setminus\operatorname{CV}(H)$.
Such paths exist because an open connected plane domain minus a
countable set is path connected. A polygonal path can be perturbed
to miss the countably many forbidden points.  Concatenation gives
$\eta(t)\to\infty$ and $L(\eta(t))\to v$, with every value of
$\eta$ noncritical for $H$.

Since $H$ is surjective, start a local inverse at $\eta(0)$.
It continues along $\eta$ for every finite parameter time.
Indeed, at a putative first obstruction, an escaping lift would
give a finite asymptotic value of $H$.  If the lift instead had a
finite accumulation point, a small disk about that point, whose
boundary image avoids the limiting target value, would trap its
final part.  The lift would converge to that point, and the
inverse-function theorem would continue it because the limiting
target value lies outside $\operatorname{CV}(H)$.  These exhaust
the alternatives and exclude an obstruction.  Thus there is a
lift $\gamma$ of the whole curve.  It escapes, since its image
$H(\gamma(t))=\eta(t)$ escapes, and
\[
 B(\gamma(t))=L(\eta(t))\longrightarrow v.
\]
This contradicts the absence of finite asymptotic values for $B$.
Consequently $L$ has neither critical points nor finite
asymptotic values.

For completeness, these two facts make every local inverse of
$L$ continuable along every finite path in $\mathbb C$: the
same preceding continuation argument has neither type of
obstruction.  The monodromy theorem on the simply connected
plane gives a global inverse.  Hence $L$ is an affine
automorphism.  Its translation-degree-one and reality identities
make it $L(z)=z+c$ with $c\in\mathbb R$.
\end{proof}

\subsection{Removing iterates from a projection}
\begin{proposition}[Peeling a critical semiconjugating projection]
\label{prop:projection-peeling}
Fix the canonical dynamics $A$ of an extra pair
for an irrational analytically
nonlinearizable Arnold map $f$.  Let
$\pi:\mathbb C^*\to\mathbb C^*$ be any holomorphic map whose
circle restriction is an orientation-preserving analytic
diffeomorphism and which satisfies
\[
 \pi A=f\pi.
\]
If $\pi$ has a critical point, there is another such holomorphic
circle map $\rho$, with the same fixed source dynamics $A$, for
which
\[
 \rho A=f\rho,\qquad \pi=\rho A=f\rho.
\]
Moreover,
\[
 \operatorname{CV}(\rho)\subset\operatorname{CV}(\pi).
\]
If $e_\pi\le2$ everywhere, then $e_\rho\le2$ everywhere as
well.  In particular, the properties
$e_\pi\le2$ and
$\operatorname{CV}(\pi)\subset\mathcal P^+(f)$ pass to $\rho$.
There is also the exact critical-value identity
\[
 \operatorname{CV}(\pi)
 =f(\operatorname{Crit}(f))\cup f(\operatorname{CV}(\rho)).
\]
\end{proposition}
\begin{proof}
Normalize $\widetilde A$ as in
Lemma~\ref{lem:canonical-lift-critical-fibers}, and let $\Pi$ be
an entire real degree-one lift of $\pi$.  Then
\[
 \Pi\widetilde A=F\Pi.
\]
The derivative $\Pi'$ has period one and a zero.  It is therefore
a transcendental entire function with infinitely many distinct
zeros.  Ng's Lemma~3 \cite{Ng2001}, with $h=\Pi'$ and
$k=\widetilde A$, gives, for each positive integer $N$, a zero
$a_N$ of $\Pi'$ and distinct points $z_1,\ldots,z_N$ satisfying
\[
 \widetilde A(z_i)=a_N,\qquad \Pi'(z_i)\ne0.
\]
Differentiation of the exact semiconjugacy gives
\[
 \Pi'(\widetilde A(z))\widetilde A'(z)
       =F'(\Pi(z))\Pi'(z).
\]
Thus $F'(\Pi(z_i))=0$ and $F(\Pi(z_i))=\Pi(a_N)$.

The critical points of the Arnold lift are simple, and each
critical-value fiber contains only one critical point, as verified
in the proof of Proposition~\ref{prop:global-holomorphic-centralizer}.
Consequently all $\Pi(z_i)$ equal one critical point $c_N$ of
$F$.  Apply Ng's common-right-factor theorem
\cite[Theorem~4]{Ng2001} to its functions
\[
 f=\Pi,\qquad g=\widetilde A,\qquad f_1=F,\qquad g_1=\Pi.
\]
The relevant local order is $e_F(c_N)=2$, independent of $N$.
The resulting generalized common right factor is independent of
$N$ and has unbounded fiber cardinalities.  It is transcendental.
By Lemma~\ref{lem:real-entire-greatest-factor}, the greatest
factor can therefore be chosen as a transcendental entire circle
lift $H$, with actual entire circle lifts $A_1,\Pi_1$ satisfying
\[
 \widetilde A=A_1H,\qquad \Pi=\Pi_1H.
\]
Lemma~\ref{lem:canonical-lift-critical-fibers} and
Lemma~\ref{lem:affine-left-factor} give $A_1(z)=z+c$ for
$c\in\mathbb R$.

Set $R(z)=\Pi_1(z-c)$.  Then $\Pi=R\widetilde A$.
Substitution in the original semiconjugacy gives
\[
 R\widetilde A^2=FR\widetilde A.
\]
The lift $\widetilde A$ is surjective: if a degree-one entire
lift omitted a value, it would omit all its integer translates,
contrary to Picard's theorem.  Cancelling it on the right gives
\[
 R\widetilde A=FR,\qquad \Pi=FR.
\]
The real entire function $R$ has translation degree one and
positive derivative on $\mathbb R$, so it descends to a
holomorphic map $\rho:\mathbb C^*\to\mathbb C^*$ with the
required analytic circle restriction.  The displayed exact
identities descend to the asserted identities for $\rho$ and
the unchanged $A$.

For each $y\in\mathbb C^*$ choose $x$ with $A(x)=y$.
The local-degree identity for $\pi=\rho A$ gives
\[
 e_\pi(x)=e_\rho(y)e_A(x).
\]
This proves both the inherited degree bound and, when
$e_\rho(y)>1$, the inclusion
$\rho(y)=\pi(x)\in\operatorname{CV}(\pi)$.
Finally, $\rho$ is surjective by the same degree-one lift
argument.  Applying the local-degree chain rule to
$\pi=f\rho$ therefore gives the asserted exact
critical-value identity.
\end{proof}

\begin{theorem}[Finite termination of projection peeling]
\label{thm:finite-peeling}
In a canonical pair model for an extra commutant of an irrational
analytically nonlinearizable Arnold map, every coordinate projection
has finitely many critical values.
\end{theorem}
\begin{proof}
Write $V_k=f^k(\operatorname{Crit}f)$ for $k\ge0$. These sets are
pairwise disjoint. The positive generations are disjoint by
Proposition~\ref{prop:projection-critical-prefix}, and none meets
$V_0$ because there is no forward relation between critical points.
Suppose a coordinate projection $\pi$ has infinitely many critical
values. Proposition~\ref{prop:projection-peeling} inductively gives
holomorphic circle projections $P_0=\pi,P_1,P_2,\ldots$ with
\[
 P_n A=fP_n,\qquad \pi=P_n A^n=f^nP_n.
\]
Every map here is surjective. Indeed, its real entire degree-one
lift is surjective, since an omitted value would give infinitely
many omitted integer translates. The same is true of $A^n$.
The local-degree chain rule and the inherited critical-value
inclusion give
\[
 e_{P_n}\le2,\qquad
 \operatorname{CV}(P_n)\subset\operatorname{CV}(\pi)
 \subset\bigcup_{k\ge1}V_k.
\]
Moreover, $\pi=f^nP_n$ implies
\[
 \operatorname{CV}(\pi)\subset
 \operatorname{CV}(f^n)\cup f^n(\operatorname{CV}(P_n)).
\]
The set $\operatorname{CV}(f^n)$ is finite, as it is contained
in $\bigcup_{k=1}^nV_k$. Thus each constructed $P_n$ has infinitely
many critical values and in particular has a critical point.
Proposition~\ref{prop:projection-peeling} therefore constructs
$P_{n+1}$. This justifies every stage of the induction with the
same source map $A$.

By Corollary~\ref{cor:normalized-infinite-critical-values}, choose
one fixed $x\in\operatorname{Crit}(A)$. At every stage the
local-degree identity is
\[
 2e_{P_n}(Ax)=e_f(P_nx)e_{P_n}(x).
\]
If $P_nx$ is critical for $f$, it belongs to $V_0$.
Otherwise $e_f(P_nx)=1$, and $e_{P_n}\le2$ forces
$e_{P_n}(x)=2$. Then $P_nx$ is a critical value of $P_n$
and belongs to a positive generation. Hence for every $n$ there
is a unique $d_n\ge0$ with $P_nx\in V_{d_n}$. In particular,
$\pi x\in V_{d_0}$ for a fixed finite $d_0$. But
\[
 \pi x=f^n(P_nx)\in V_{n+d_n},
 \qquad d_0=n+d_n\ge n.
\]
Disjointness of the generations gives the displayed equality,
which is impossible for $n>d_0$. Thus no coordinate projection
can have infinitely many critical values.
\end{proof}

\subsection{Irrational rigidity and its consequences}
\begin{theorem}[Nonlinearizable irrational rigidity]
\label{thm:irrational-nonlinearizable-rigidity}
If $f=f_{a,b}$, $0<b<(2\pi)^{-1}$, has irrational rotation number
and is not analytically linearizable, then
\[
 \Cent(f)=\langle f\rangle.
\]
\end{theorem}
\begin{proof}
Suppose $h\in\Cent(f)\setminus\langle f\rangle$ and form its
canonical pair model from
Proposition~\ref{prop:commuting-graph-parabolic}.
Theorem~\ref{thm:finite-peeling} says that both projections have
finitely many critical values.
Theorem~\ref{thm:bounded-critical-depth-rigidity} then gives
$h\in\langle f\rangle$, a contradiction. Integer iterates
always commute with $f$, which proves equality.
\end{proof}

\begin{corollary}[Torsion, roots, and simultaneous linearization]
\label{cor:irrational-rigidity-consequences}
For an irrational analytically nonlinearizable Arnold map $f$ with rotation number $\alpha$,
its analytic centralizer has no nonidentity finite-order element.
If $q\ge1$, $m\in\mathbb Z\setminus\{0\}$, and $g\in\Diff$ satisfy
$g^q=f^m$, then $g=f^k$ for an integer $k$ and $qk=m$.
If an irrational Arnold map has an analytic commutant with rotation
number $\beta\notin\mathbb Z\alpha\pmod1$, it is analytically
linearizable and the same analytic coordinate linearizes both maps.
\end{corollary}
\begin{proof}
For $m\ne0$, $g$ commutes with $f^m$. By Denjoy's theorem,
a topological coordinate takes $f$ to $R_\alpha$ and $f^m$ to
$R_{m\alpha}$. Every orientation-preserving homeomorphism commuting
with this irrational rotation is a rotation, so $g$ commutes with
$f$. Theorem~\ref{thm:irrational-nonlinearizable-rigidity} gives
$g=f^k$. Its irrational rotation number implies $qk=m$.
The finite-order assertion follows directly from
$\Cent(f)=\langle f\rangle$ and irrationality. Finally,
the stated condition on $\beta$ excludes the iterate alternative
in Theorem~\ref{thm:complete-centralizer}. In a coordinate
linearizing $f$, its commutant is a rotation by density of the
irrational rotation orbit.
\end{proof}

\raggedbottom
\section{The classification and its scope}

The centralizer classification is the following dichotomy throughout
$a\in\mathbb R/\mathbb Z$, $0<b<(2\pi)^{-1}$.
\begin{center}
\small
\begin{tabular}{@{}p{.29\textwidth}p{.31\textwidth}p{.32\textwidth}@{}}
\toprule
Parameter class & Analytic centralizer & Result\\
\midrule
Hyperbolic rational & $\langle f\rangle$ & Theorem~\ref{thm:hyperbolic-rigidity}\\[4pt]
Parabolic rational & $\langle f\rangle$ & Avila--Cheraghi--Eliad\\[4pt]
Linearizable irrational & $\varphi^{-1}\{R_t:t\in\mathbb T\}\varphi$ & Corollary~\ref{cor:centralizer-forms}\\[4pt]
Nonlinearizable irrational & $\langle f\rangle$ & Theorem~\ref{thm:irrational-nonlinearizable-rigidity}\\
\bottomrule
\end{tabular}
\end{center}
The last theorem simultaneously excludes finite torsion, extra
rationally dependent commutants, and rationally independent irrational
commutants. It uses neither a Diophantine hypothesis on the rotation
number nor a smallness condition beyond the diffeomorphism range.

The continuation statements in its proof have specific domains.
Inou's normalization gives the global surface and image-germ uniqueness.
The accessible-end lemma is used for the source dynamics, not to
declare a projection single-valued or proper. The greatest-factor
quotient carries translation and reflection by explicit descent of
its fiber relation. Finally, paths in the affine-left-factor lemma
are lifted only after their critical-value and asymptotic-value
obstructions have been excluded. No continuation assertion is
inferred merely from full Julia set, inverse-orbit density, or the
number of Arnold critical points.

On a fixed irrational slice, the Herman-ring threshold identifies
the linearizable interval. At every admissible parameter outside
that interval, including an admissible threshold endpoint, the
centralizer is the iterate group. An explicit arithmetic expression
for $b_*(\theta)$ is a different parameter problem and is not proved
here.

\end{document}